\documentclass[12pt]{article}
\usepackage{microtype,amsmath, amsthm, amssymb, graphicx, hyperref, fullpage, charter, verbatim}
\usepackage{dsfont}

\newtheorem{theorem}{Theorem}
\newtheorem{lemma}[theorem]{Lemma}
\newtheorem{corollary}[theorem]{Corollary}
\newtheorem{proposition}[theorem]{Proposition}

\newtheorem{claim}[theorem]{Claim}
\newtheorem*{claim*}{Claim}
\newtheorem*{fact*}{Fact}
\theoremstyle{remark}
\newtheorem{remark}{Remark}

\usepackage[dvipsnames]{xcolor}
\definecolor{linkblue}{named}{NavyBlue}
\hypersetup{colorlinks=true, linkcolor=linkblue, anchorcolor=linkblue,
  citecolor=linkblue, filecolor=linkblue, menucolor=linkblue,
  urlcolor=linkblue} 

\definecolor{darkblue}{rgb}{0,0,0.7} 
\definecolor{darkred}{rgb}{0.7,0,0} 
\definecolor{darkgreen}{rgb}{0,0.5,0} 

\newcommand{\term}[1]{{\color{BlueViolet}\it #1}}

\def\outB{\mathcal{B}}

\def\RR{\mathbb{R}}
\def\one{\mathds{1}}

\def\bei{e_i}
\def\bej{e_j}

\def\beone{e_1}
\def\betwo{e_2}

\def\barc{\bar{c}}

\def\cO{{\mathcal O}}
\def\cC{{\mathcal C}}
\def\cR{{\mathcal R}}

\def\cB{{\mathcal B}}

\def\cP{{\mathcal P}}

\def\bx{\mathbf{x}}

\def\ysing{\tau_d}
\def\cbH{\mathbb{H}}
\DeclareMathOperator{\area}{area}
\DeclareMathOperator{\vol}{vol}

\def\boxvert{\raisebox{-0.15ex}{\rotatebox{90}{\( \boxminus\)}}}

\input{pdffig.sty}
\graphicspath{{Figures/}}

\title{Rectangulations in any Dimension:\\ 
Geometry and Combinatorics} 

\author{Jean Cardinal\thanks{Universit\'e libre de Bruxelles, Belgium. 
E-mail: \href{jean.cardinal@ulb.be}{jean.cardinal@ulb.be}}, \ 
Stefan Felsner\thanks{Technische Universität Berlin, Germany.
E-mail: \href{felsner@math.tu-berlin.de}{felsner@math.tu-berlin.de}}, \ 
\'Eric Fusy\thanks{Univ Gustave Eiffel, CNRS, LIGM, Marne-la-Vallée,  France.
  E-mail: \href{eric.fusy@univ-eiffel.fr}{eric.fusy@univ-eiffel.fr}}}
  
\begin{document}

\maketitle
\sloppy

\begin{abstract}
  Rectangulations, defined as tilings of an axis-aligned rectangle by smaller rectangles, are well-studied geometric objects finding applications, among others, to integrated circuit design.
  Combinatorial equivalence classes of rectangulations exhibit rich structures involving algebraic, analytic, order-theoretic, and polyhedral combinatorics.
  
  We consider $d$-dimensional rectangulations, defined as a tiling of a $d$-dimensional axis-aligned box by smaller boxes. We restrict to generic $d$-rectangulations, in which no point is contained in more than $d+1$ boxes.
  We first show that these are exactly the generic $d$-floorplans recently defined by Bonichon, Muller, and Tanasa (Electron. J. Comb.,~2026). 
  We consider \textit{weak equivalence} classes of $d$-rectangulations, which generalize the familiar notion in dimension $d=2$.

  Our main result is that all $d$-rectangulations can be constructed from 2-dimensional rectangulations by two elementary operations that we call \textit{thickening} and \textit{substitution}.
  From this characterization, we obtain an expression for the generating function of weak equivalence classes of $d$-rectangulations and an asymptotic estimate for the counting coefficients, of the form $c_d\,\gamma_d\,\!^n\,n^{-\alpha}$, with $\alpha=4$ for $d\in\{2,3\}$  and $\alpha=3/2$ for $d\geq 4$, and computable constants $c_d$ and $\gamma_d$.
  From the characterization, we also obtain special geometric representations: 
  in the weak class of a $d$-rectangulation, besides the diagonal representative, there is a unique representative realizing preassigned volumes (volume universality), and representatives where each flat contains one point of a given set of points in general position. 
  We expect that the characterization will find further applications.
\end{abstract}

\section{Introduction}

Triangulations are a classical topic in engineering, computer graphics, topology, and combinatorics.
In combinatorics, it is connected to what is now known as Catalan combinatorics and the theory of associahedra,
see \cite{Stan15,PSZ23} and references therein.
Similarly, the definition of a \term{rectangulation} as a tiling of an axis-aligned rectangle by a finite number of smaller rectangles gave rise to a closely related and surprisingly rich theory involving many subfields of combinatorics such as Baxter bijections~\cite{MR2763051}, generalized permutahedra~\cite{MR4833064}, combinatorial Hopf algebras~\cite{MR2871762}, permutation languages~\cite{MM23}, and representations of planar graphs~\cite{f-rsrpg-13}.

\subsection{Summary}

\begin{figure}
  \begin{center}
  \includegraphics[page=4, width=.7\textwidth]{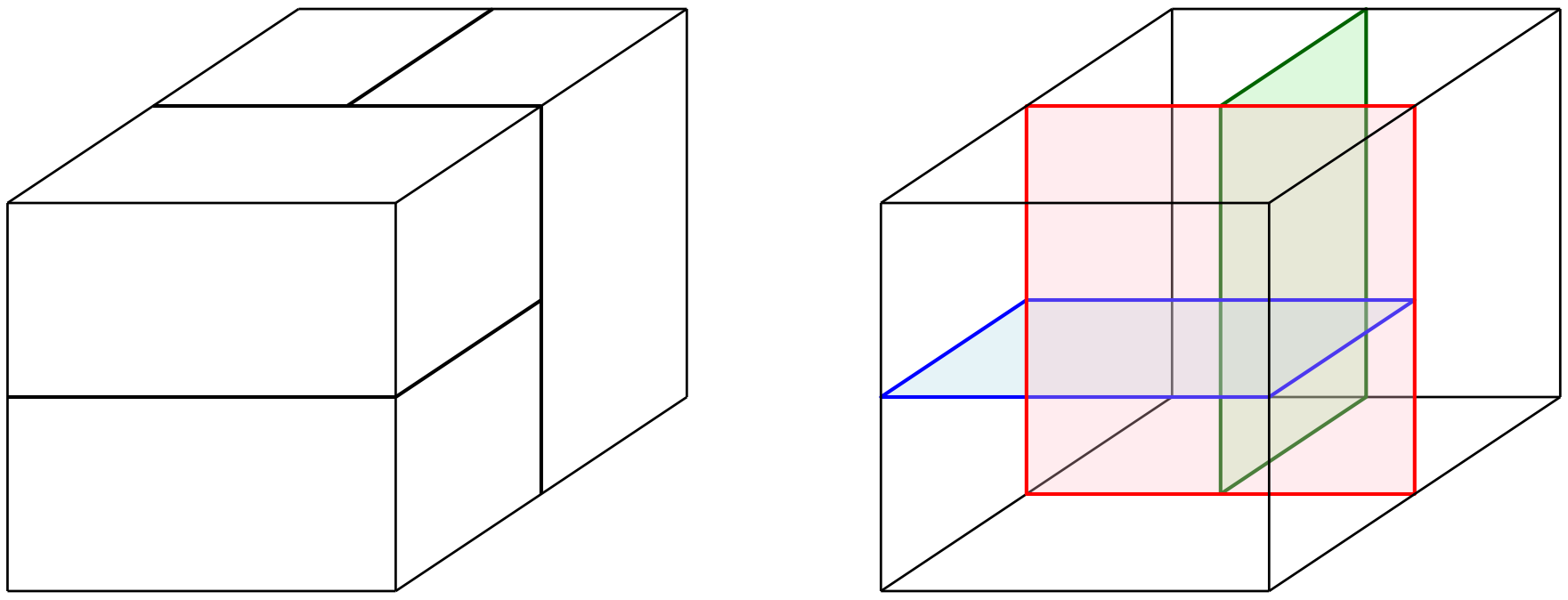}
  \end{center}
  \caption{\label{fig:example}Example of a generic 3-rectangulation with four blocks.}
\end{figure}

\begin{figure}[h!]
  \begin{center}
  \includegraphics[page=6, width=.7\textwidth]{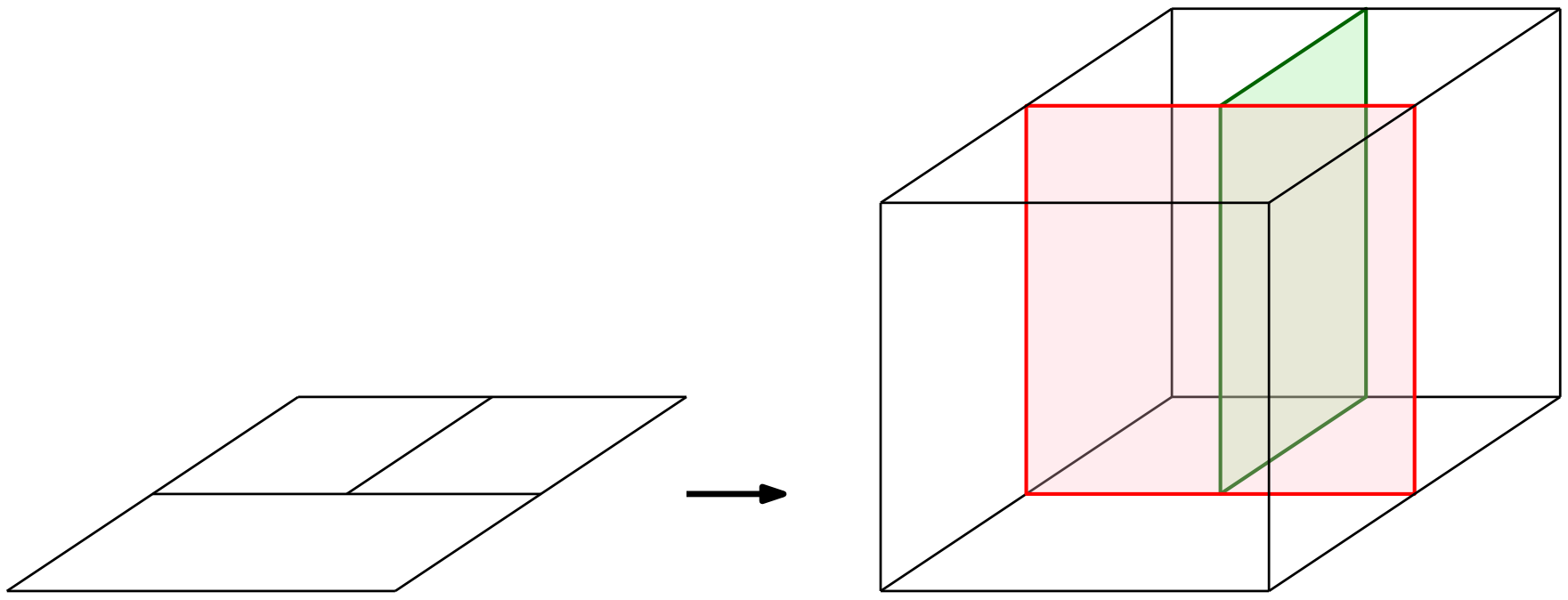}
  \end{center}
  \caption{The thickening operation.}
  \label{fig:thickening}
\end{figure}
\begin{figure}[h!]
  \begin{center}
  \includegraphics[page=5, width=.7\textwidth]{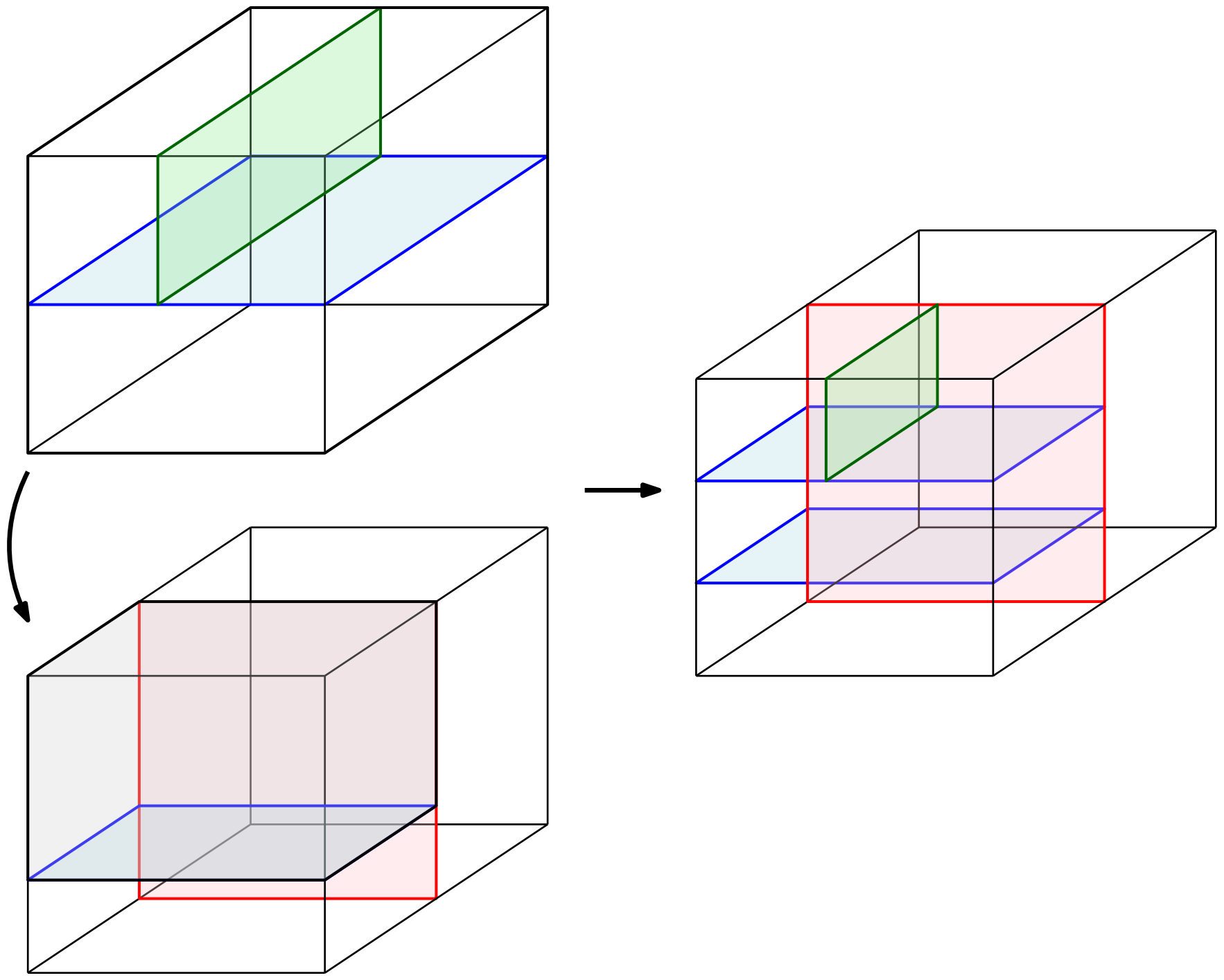}
  \end{center}
  \caption{The substitution operation.}
  \label{fig:substitution}
\end{figure}

The goal of this paper is to give a solid ground to, and extend, the theory of rectangulations in arbitrary, higher dimensions.
We define \term{$d$-rectangulations} as tilings of an axis-aligned outer box in $\RR^d$ by a finite number of smaller boxes, that we call \term{blocks}.
We define a notion of \term{generic} rectangulation, similar to that of a geometric configuration in general position, that avoids unwanted degeneracies.
Figure~\ref{fig:example} gives an example of a generic $3$-rectangulation composed of four blocks.

We then define combinatorial equivalence classes among generic rectangulations, that only preserve some of their combinatorial features.
This work has already been initiated by Felsner, Knauer, and Ueckerdt~\cite{FKU25} for the case $d=3$, and by Bonichon, Muller, and Tanasa~\cite{BMT26} for arbitrary dimensions.
We extend these works by providing a simpler but equivalent genericity criterion, namely that no point in the interior of the outer box belongs to more than $d+1$ blocks, and more generally that points lying on an $i$-dimensional face of the outer box cannot belong to more than $i+1$ blocks.

Our main result is that any generic $d$-dimensional rectangulation can be obtained from 2-dimensional rectangulations by applying two simple operations.
The first operation is the \term{thickening} of a $(d-1)$-rectangulation into a $d$-rectangulation, obtained simply by multiplying every block with a fixed interval in the new direction.
The second operation, the \term{substitution}, consists of embedding a $d$-rectangulation into one of the blocks of another $d$-rectangulation.
The two operations are illustrated in Figures~\ref{fig:thickening} and~\ref{fig:substitution}, respectively.

Perhaps surprisingly, we can show that these two operations, starting with arbitrary two-dimensional rectangulations, are sufficient to construct any $d$-rectangulation.

\begin{theorem}[Informal]
  \label{thm:main}
  Every $d$-rectangulation can be obtained from thickening and substitution operations, starting from two-dimensional rectangulations.
\end{theorem}

The proof of this result is elementary. 
Note that in particular, we can restrict our two-dimensional building blocks to \term{prime} rectangulations, those two-dimensional rectangulations that cannot be obtained by a substitution operation.
These prime rectangulations are in bijection with the prime 2-orientations studied by Felsner, Fusy, and Noy~\cite{FFN10}.

This structural result first allows us to obtain an expression for the generating function of weak equivalence classes of $d$-rectangulations. For exact enumeration this yields an algorithm of bit-complexity $\tilde{O}(n^{5/2})$ to compute the $n$ first counting coefficients.   
  For asymptotic enumeration, singularity analysis of the generating function yields an asymptotic estimate of the counting coefficients, of the form $\!c_d\ \!\gamma_d\ \!^n\ \!n^{-\alpha}$, with $\alpha=4$ for $d\in\{2,3\}$ and $\alpha=3/2$ for $d\geq 4$, and computable constants $c_d$ and  $\gamma_d$ (with $\gamma_d\sim 4d$). 
  For comparison, models of discrete $d$-dimensional spaces extending discrete planar surfaces (planar maps) have been developed in mathematical physics; these arise from  diagrams representing the dominating   contributions in the expansion of matrix/tensor integrals~\cite{gurau2017random}. 
  But in dimension $d\geq 3$ the asymptotic counting estimate has typically the polynomial correction $n^{-3/2}$ of tree families, while for $d=2$ the polynomial correction $n^{-5/2}$ is the one of planar maps. We find it interesting that weak $d$-rectangulations provide a combinatorially tractable model where the polynomial correction ---here $n^{-4}$ associated to the enumeration of 2-oriented planar quadrangulations--- is the same in dimension three as in dimension two (however it still does not provide a model where the three-dimensional behaviour differs from both the two-dimensional behaviour and the tree behaviour). 

The fact that $d$-rectangulations can be composed from 2-rectangulations can also be used to show that certain geometric properties of 2-rectangulations carry over to $d$-rectangulations. 
We first exemplify this by showing that  weak classes of $d$-rectangulations are \term{volume-universal}: for every assignment of volumes to boxes there is a unique representative in the weak class whose boxes have the prescribed volume. 
In a second example we show that the $n$ flats (maximal unions of cohyperplanar facets) of a $d$-rectangulation with $n+1$ blocks can be shifted so that each flat contains one point of a given set of $n$ points in general position.

\subsection{Plan of the paper}

Section~\ref{sec:definition} is dedicated to the basic definitions and properties of $d$-rectangulations, including the equivalence with the notion of \term{generic $d$-floorplans} proposed by Bonichon et al.~\cite{BMT26}.
In Section~\ref{sec:equivalence}, we define the \term{weak equivalence} relation between $d$-rectangulations, that allows the definition of combinatorial equivalence classes of $d$-rectangulations.
In Section~\ref{sec:decomposition}, we give the proof of Theorem~\ref{thm:main}.
In Section~\ref{sec:counting}, we use the structural result to describe and analyze the generating functions of equivalence classes of $d$-rectangulations.
Finally, Section~\ref{sec:geometry} elaborates on specific geometric representations of $d$-rectangulations. 

\subsection{Combinatorics of two-dimensional rectangulations}

In the remainder of this introductory section, we briefly recall the main research threads on the topic of (two-dimensional) rectangulations.
We also outline the main results of previous papers involving higher-dimensional generalizations.

\paragraph{Definitions}
Given an axis-aligned rectangle $\outB$, a \term{rectangulation} $\cR$ of $\outB$ is a finite collection of interior-disjoint axis-aligned closed rectangles whose union is exactly $\outB$.
Each such rectangle is called a \term{block} of $\cR$ and $\cB$ itself is called the \term{outer rectangle}.
A \term{segment} of $\cR$ is an inclusionwise maximal vertical or horizontal line segment formed by a union of block edges.
A rectangulation is said to be \term{generic} if no point is contained in more than three blocks.
In a generic rectangulation, a pair of segments can intersect only at the endpoint of exactly one of them, forming one of the shapes $\top, \bot, \vdash$ or $\dashv$.

\paragraph{Weak and strong equivalence}
Two main combinatorial equivalence relations between rectangulations have been defined~\cite{MR4882078}.
The \term{weak equivalence} relation preserves the incidence between segments, but the segments can be shifted and the adjacency relation between blocks need not be preserved.
This gives rise to equivalence classes called \term{mosaic floorplans} or \term{diagonal rectangulations}.
The latter term is used because every weak equivalence class has a representative rectangulation in which all blocks intersect the main diagonal of the outer rectangle $\outB$.
\term{Strong equivalence}, on the other hand, is a refinement of weak equivalence in which the adjacency relation between blocks is preserved.
Both equivalence relations can be defined via the \term{weak} and \term{strong partial orders} on the blocks of the rectangulation~\cite{MR4014603,MR4882078}.
We refer to the equivalence classes as \term{weak rectangulations} and \term{strong rectangulations}, respectively.

\paragraph{Pattern-avoiding permutations and quotients of the weak order}

Weak rectangulations (or equivalently, mosaic floorplans or diagonal rectangulations) are counted by \term{Baxter permutations}~\cite{MR184217}, which avoid the vincular patterns $\{ 2\underline{41}3, 3\underline{14}2 \}$ (where underlined elements must appear consecutively).
A simple bijection is given by Ackerman, Barequet, and Pinter~\cite{ABP06}.
Law and Reading also give explicit bijections with \term{twisted Baxter permutations}~\cite{MR2871762} avoiding the patterns $\{2\underline{41}3, 3\underline{41}2\}$, and describe a lattice on diagonal rectangulations obtained as a quotient of the weak Bruhat order on permutations.
A similar lattice for strong rectangulations is described by Reading~\cite{R12}.
We refer to \cite{MR4882078} for an overview.

Asinowski, Barequet, Bousquet-M\'elou, Mansour, and  Pinter~\cite{MR3084577} consider other families of forbidden patterns related to Baxter permutations, with bijections to other equivalence classes of rectangulations.

\paragraph{Bipolar orientations, separating decompositions, and twin binary trees}

\begin{figure}[htb]
    \centerline{\input{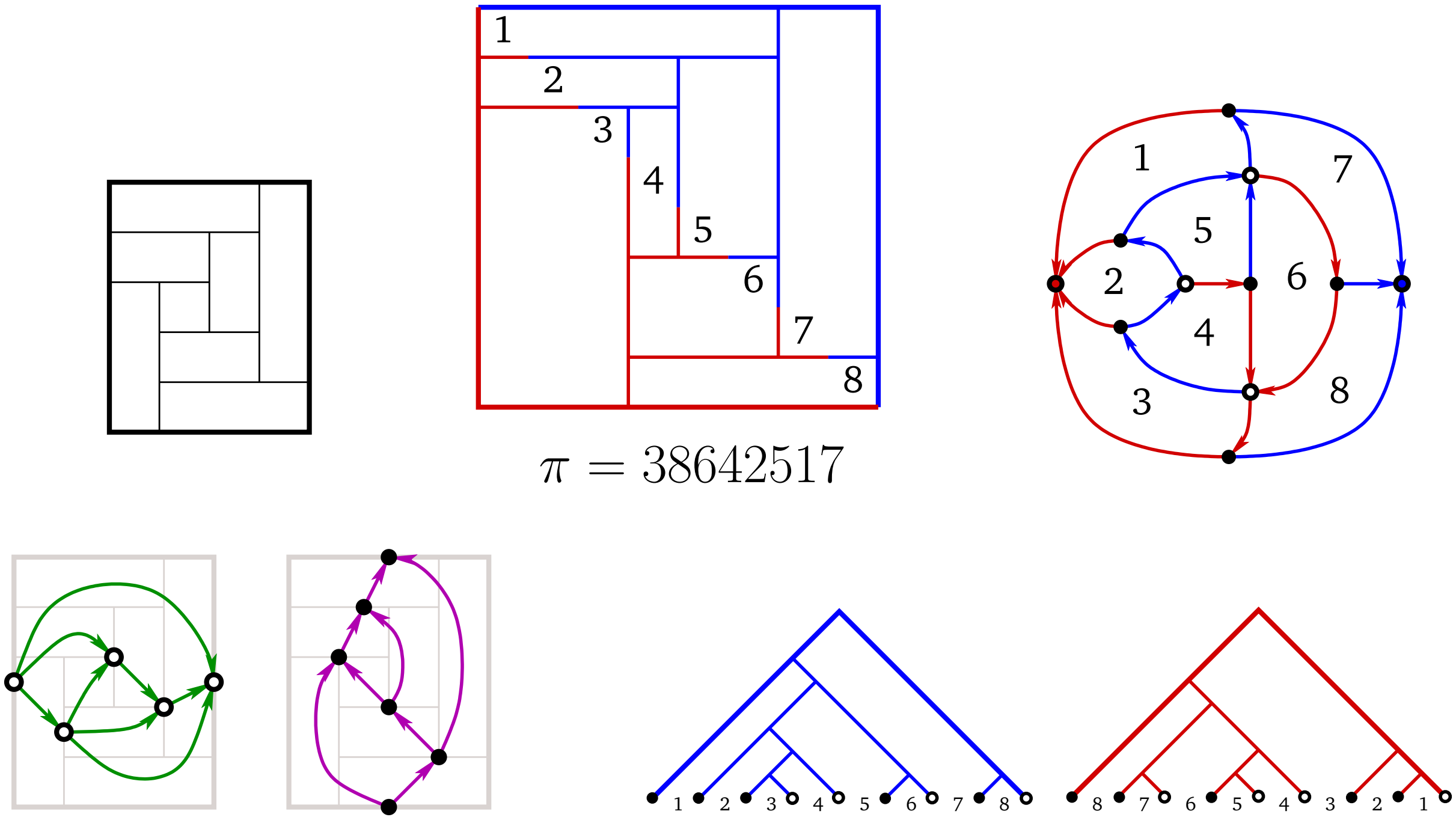}}
    \caption{A rectangulation, its diagonal representative, the Baxter permutation $\pi$ obtained by block deletion at the lower-left corner, its separating decomposition, its pair of dual bipolar orientations, and its twin binary trees. The bijections can be guessed from the figure, for details see \cite{MR2763051}.\label{fig:weak-bijectio}}
    \end{figure}

Felsner, Fusy, Noy, and Orden~\cite{MR2763051} (see also~\cite{dulucq1998baxter,MR2734180}) gave further bijections between weak rectangulations and many other combinatorial structures.
In particular, they showed that weak rectangulations with $k$ horizontal segments and $\ell$ vertical segments are one-to-one with
Baxter permutations of $[k + \ell + 1]$ with $k$ descents and $\ell$ rises,
twin binary trees with $k + 1$ left leaves and $\ell + 1$ right leaves,
plane bipolar orientations with $k + 2$ faces and $\ell + 2$ vertices, and separating decompositions with $k + 2$ white vertices and $\ell + 2$ black vertices.
A visual summary of those bijections is given in Figure~\ref{fig:weak-bijectio}.

\calc_figscale{55}%


The combinatorics of mosaic floorplans have also been studied in the context of floorplanning in VLSI design, see for instance Yao, Chen, Cheng, and Graham~\cite{YCCG03}, Fujimaki and Takahashi~\cite{FT07, TF08}, and Fujimaki, Inoue, and Takahashi~\cite{FIT09, TFI09, ITF09}.

\paragraph{Hopf algebras}

Weak rectangulations have been shown to yield a Hopf algebra $\mathrm{dRec}$, previously described as a subalgebra of the Malvenuto-Reutenauer Hopf algebra of permutations~\cite{MR2142177, giraudo2011algebraic,MR2871762}.
A similar Hopf algebra on strong rectangulations has been described by Meehan~\cite{MR3697823}.

\paragraph{Quotientopes}

By gluing together braid fans belonging to the same equivalence classes of a quotient of the weak Bruhat order on permutations, we obtain fans that have been shown to be normal fans of polytopes, called \term{quotientopes}, by Pilaud and Santos~\cite{MR3964495}.
Realizations of quotientopes as Minkowski sums of simpler polytopes have been proposed by Pilaud, Padrol, and Ritter~\cite{MR4584712}.
For the quotients corresponding to the weak and strong rectangulations, we obtain the (weak and strong) \term{rectangulotopes}, described by Law and Reading~\cite{MR2871762} and Cardinal and Pilaud~\cite{MR4833064}.
Rectangulotopes are to rectangulations what associahedra are to triangulations: their vertices are one-to-one with rectangulations, and their skeletons yield natural \term{flip graphs} on rectangulations.

\paragraph{Pattern avoidance}

A recent line of work, initiated by Merino and M\"utze~\cite{MM23}, considers rectangulation that avoid some patterns. Guillotine rectangulations, for instance, can be defined as rectangulations that avoid a \term{windmill} pattern.
Asinowski and Banderier~\cite{MR4818678}, and Asinowski and Polley~\cite{MR4979033} give analytical and counting results on families of rectangulations avoiding certain patterns.

\subsection{Previous works on $d$-dimensional rectangulations}

Extending the theory of rectangulations to dimension three and above is unarguably a natural research direction.

Ackerman,  Barequet, Pinter, and Romik~\cite{MR2211101}, and Asinowski, Barequet Mansour, and Pinter~\cite{ABMP14} studied the combinatorics of $d$-dimensional guillotine rectangulations, obtained by recursively splitting blocks in one of the $d$ directions.
In his PhD thesis~\cite{AckermanPhD}, Ackerman considered three-dimensional \term{partitions by rectangles}, in which flats (see Section~\ref{subsec:flats} for definitions) are rectangles. 
The block deletion procedure is described (see Section~\ref{subsec:flats}), as well as a decomposition theorem similar to ours, and recurrences for the counting coefficients (the first 15 coefficients are computed).


Felsner, Knauer, and Ueckerdt~\cite{FKU25} studied the touching graphs of flats of three-dimensional rectangulations. 
They refer to 3-rectangulations as \term{plattenbauten} (a reference to a German name for buildings constructed from prefabricate concrete slabs).
The two main results of~\cite{FKU25} are (i) a proof that every 3-colorable planar graph is the touching graph of a 3-rectangulation, (ii) a characterization of touching graphs of 3-rectangulations in terms of four local properties.

Finally, Bonichon, Muller, and Tanasa~\cite{BMT26} defined \term{generic $d$-floorplans} in full generality, and proved a bijection between $2^{k-1}$-floorplans and $(k-1)$-tuples of permutations (or \term{$k$-permutations}) characterized by forbidden vincular patterns.
These $k$-permutations (called \term{sub-Baxter}) are included in, but distinct from the \term{Baxter $k$-permutations} described by Bonichon and Morel~\cite{MR4503208}.

Partitions by rectangles, plattenbauten, and three-dimensional floorplans are the same objects, and our results extend the theory initiated in those three works.
In particular, we address the problem of characterizing generating functions for the number of $d$-rectangulations, a problem explicitly left open by Bonichon et al.~\cite{BMT26}.

\section{Generic $d$-rectangulations}
\label{sec:definition}

We use the notation $[d]:=\{1,2,\ldots ,d\}$ throughout.
We consider objects in $\RR^d$ and will refer to the canonical base vectors as $\{\bei : i\in d\}$.
A hyperplane orthogonal to one of the $\bei$ will be referred to as an \term{orthogonal hyperplane}.
A hyperplane orthogonal to the $i$th axis will be referred to as an \term{$i$-plane}.
A \term{box} in $\RR^d$ is a cartesian product of the form $\prod_{i\in [d]} I_i$, where the $I_i$ are closed intervals in $\RR$.
A box is \term{$k$-dimensional} if exactly $k$ of these intervals have strictly positive lengths.

Given a $d$-dimensional box $\outB$, a \term{$d$-rectangulation} of $\outB$ is a finite collection of interior-disjoint $d$-dimensional boxes whose union is $\outB$.
We refer to these boxes as the \term{blocks} of the rectangulations.

We first give a novel simple definition of genericity for $d$-rectangulation, and prove that this definition is equivalent to those of previous works.

\subsection{Definition}

In dimension $d=2$, a rectangulation is said to be generic when every point belongs to at most three blocks~\cite{R12}.
We propose the following natural generalization of genericity in $\RR^d$ for any $d\geq 2$:

\begin{quote}
A $d$-rectangulation of a box $\outB$ is \term{generic} if and only if for any $i\in [d]$, any point lying on an $i$-dimensional face of $\outB$ is contained in at most $i+1$ blocks.
\end{quote}

\begin{figure}
  \begin{center}
    \includegraphics[page=1, width=.3\textwidth]{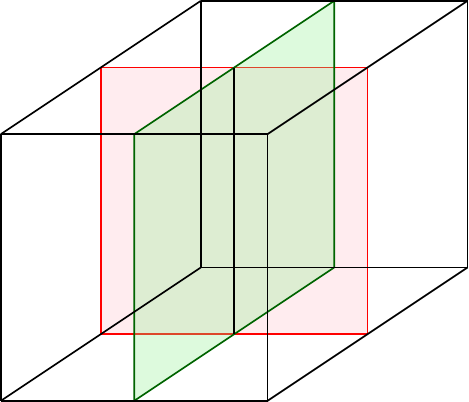}
    \hspace{1cm}
    \includegraphics[page=2, width=.3\textwidth]{Figures/d-rectangulations-figures.pdf}
  \end{center}
  \caption{\label{fig:generic}Examples of non-generic 3-rectangulations.
    The 3-rectangulation on the left has two points on a facet of the cube that are contained in $4>2+1$ blocks.
  The one on the right has the middle point contained in $5>3+1$ blocks.}
\end{figure}

In particular, any point of $\outB$ is contained in at most $d+1$ blocks.
The $3$-rectangulation of Figure~\ref{fig:example} is generic.
Examples of non-generic $3$-rectangulations are given in Figure~\ref{fig:generic}.
Observe that genericity is hereditary, in the sense that any intersection of a generic $d$-rectangulation with an $i$-dimensional face of $\outB$ is a generic $i$-rectangulation.
In fact, we have the following stronger lemma.
A $(d-1)$-dimensional \term{section} of a $d$-rectangulation~$\cR$ is the $(d-1)$-rectangulation obtained by intersecting $\cR$ with an orthogonal hyperplane that does not contain any facet of a block in $\cR$.
By taking sections of sections, we can define $i$-dimensional sections for every $i\in [d-1]$.
We prove that genericity is hereditary with respect to sections as well.

\begin{lemma}
  \label{lem:section}
  An $i$-dimensional section of a generic $d$-rectangulation $\cR$ is a generic $i$-rectangulation.
\end{lemma}
\begin{proof}
  It is sufficient to prove it for $(d-1)$-dimensional sections.
  Consider a section $\cR'$ of~$\cR$ defined by an $i$-plane $h$ and suppose for the sake of contradiction that $\cR'$ is not generic.
  Then there exists a point $p$ that lies on a $j$-dimensional face of $\outB\cap h$, hence in a $(j+1)$-dimensional face of $\outB$, that is contained in $j+2$ blocks of $\cR'$, for some $j\in [d-1]$.
  We can translate the hyperplane $h$ together with the point $p$ in either direction parallel to $\bei$ until one of the following two things happen:
  (i) the point $p$ hits a new block of $\cR$, or (ii) the hyperplane $h$ reaches the the boundary of $\outB$.
  In the first case, the translated point $p$ lies in a $(j+1)$-dimensional face of $\outB$, and is now contained in $j+3$ blocks of $\cR$.
  In the second case, the translated point $p$ now lies in a $j$-dimensional face of $\outB$, and is contained in $j+2$ blocks of $\cR$.
  In both cases, this contradicts the genericity of $\cR$.
\end{proof}

We observe that genericity of lower-dimensional sections is not sufficient for a $d$-rectangulation to be generic:
an example is given by the 3-rectangulation on the right in Figure~\ref{fig:generic}, all two-dimensional sections of which are generic.

\subsection{Configuration at corners}

A \term{corner} of a $d$-rectangulation $\cR$ is a vertex of one of its blocks.
As a first step towards understanding the general structure of $d$-rectangulations, it is useful to understand what kind of local configuration can be observed around a corner.
In 2-rectangulations, the boundaries of the blocks around an interior corner, up to a rotation, always form a $\vdash$ shape.
In dimension $d$, we show that such a configuration is also unique, up to symmetries.

We describe configuration at corners in terms of partitions of the Boolean lattice into intervals. 
Let us consider a corner $c$ lying in the interior of $\outB$, and a small axis-aligned hypercube containing $c$.
The set of $i$-planes containing $c$, for $i\in [d]$, partition this cube into $2^d$ orthants.
We can label the orthants naturally by elements of $2^{[d]}$, so that the unique orthant covered by a block with corner $c$ is associated with $\emptyset$, and for each $i$ there is an orthogonal hyperplane separating the orthants whose label contains $i$ from those not containing $i$.
The blocks of $\cR$ having $c$ on their boundary yield a partition of this set of orthants into convex parts.
For $i\in [d]$, we let $S_i\subseteq 2^{[d]}$ be the set of all nonempty subsets of $[d]$ whose smallest element is $i$.
We define the collection $\{\emptyset\}, S_1, S_2, \ldots , S_d = \{\{d\}\}$ as the \term{canonical partition} of $2^{[d]}$.
The canonical partition for $d=3$, for example, is $\{\emptyset\}, \{\{1\},\{1,2\},\{1,3\},\{1,2,3\}\}, \{\{2\}, \{2, 3\}\}, \{\{ 3\}\}$.

\begin{lemma}
  \label{lem:corner}
  The partition of $2^{[d]}$ induced by the blocks incident to an interior corner $c$ of a generic $d$-rectangulation is, up to a permutation of the coordinates, isomorphic to the canonical partition.
\end{lemma}
\begin{proof}
  It is useful to consider the Boolean lattice obtained by ordering the elements of $2^{[d]}$ by inclusion.
  Recall that for $x\leq y$ the \term{interval} $[x, y]$ in a poset is the set of elements $\{z : x\leq z \leq y\}$.
  We first observe that since each part of the partition is convex, the parts must be intervals in the Boolean lattice. We also have that since $c$ is a corner, one of this interval consists of a single orthant, which we labeled with the empty set $\emptyset$. Finally, since the $d$-rectangulation is generic, the number of intervals in the partition is at most $d+1$.

  It remains to observe that, up to a permutation of the coordinates, the canonical partition is the only feasible partition. Indeed, the singletons $\{i\}$, for $i\in [d]$, must all belong to distinct intervals, since they are incomparable. Hence they must all be endpoints of the other $d$ intervals in the partition, together with the singleton $\{\emptyset\}$. One interval in the partition has to contain the subset $[d]$, and we can assume without loss of generality that it is the interval $[\{1\}, [d]] = S_1$. Then one interval must contain the unique maximal set remaining, $\{2,3,\ldots, d\}$, and we can assume it is $[\{ 2\}, \{2,3,\ldots, d\}]=S_2$. Repeating this argument $d$ times yields the canonical partition. 
\end{proof}

\begin{figure}
  \begin{center}
  \includegraphics[page=3, width=.6\textwidth]{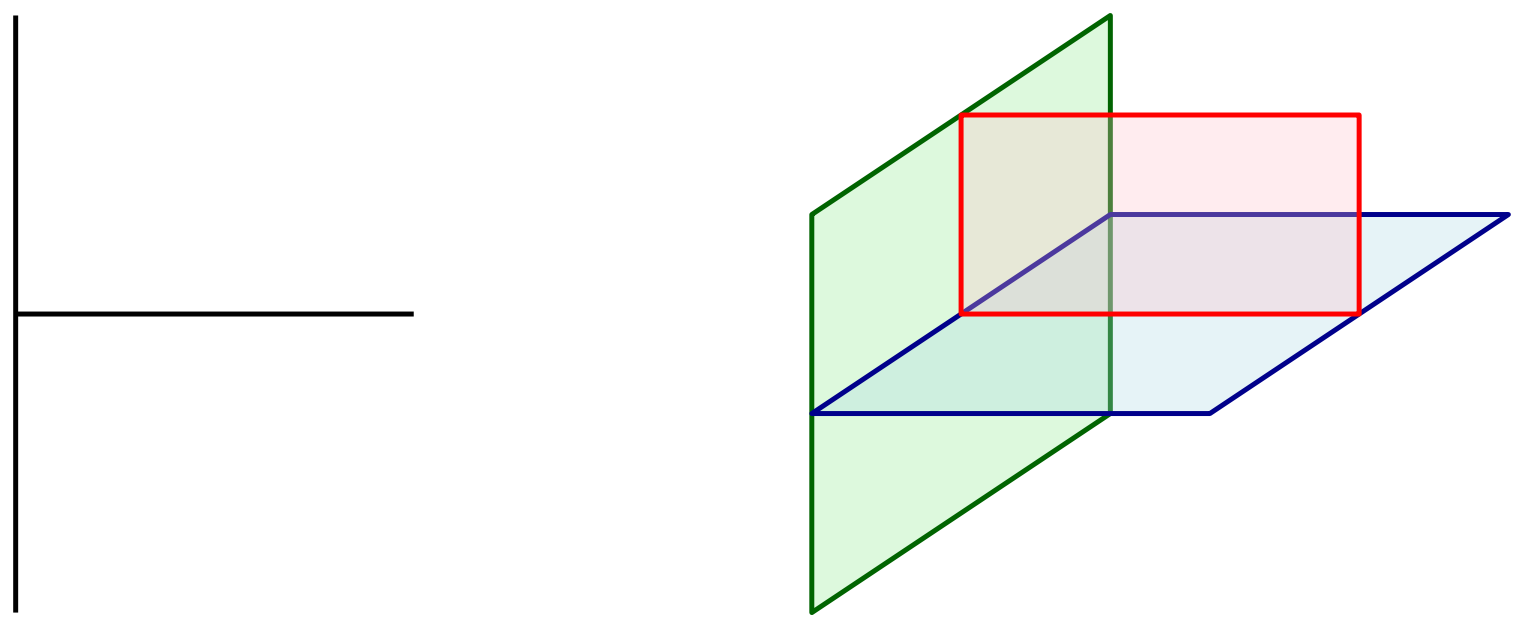}
  \end{center}
  \caption{\label{fig:corner}Corners in generic 2 and 3-rectangulations.}
\end{figure}

The same statement holds in dimension $i$ for corners that lie on an $i$-dimensional face of the outer box $\outB$.
Figure~\ref{fig:corner} illustrates the canonical partitions at corners in dimension 2 and 3.
Note that generic rectangulations may have points that are tight for the genericity condition, say interior points contained in $d+1$ blocks, but that are not corners.
An example can be seen on Figure~\ref{fig:example}, where the middle point is on the boundary of the four blocks, but is not a corner.

\subsection{Flats}
\label{subsec:flats}

Every block in a $d$-rectangulation has a pair of facets orthogonal to $\bei$ for each $i\in [d]$.
Consider the union of a collection of such facets lying in the same orthogonal hyperplane.
A \term{flat} of a $d$-rectangulation is a connected component of such a union.
A flat orthogonal to $\bei$ will be referred to as an \term{$i$-flat}.
In dimension $d=2$, the flats are the \term{segments} of the $2$-rectangulation.
The genericity condition in dimension $2$ implies that segments of a $2$-rectangulation are interior-disjoint.
The same holds for flats of a generic $d$-rectangulation with $d\geq 3$.

\begin{lemma}
  \label{lem:flats}
  The flats of a generic $d$-rectangulation are interior-disjoint $(d-1)$-dimensional boxes.
\end{lemma}

From Lemma~\ref{lem:flats}, we also obtain the following.
\begin{corollary}
  \label{cor:numblocks}
  A generic $d$-rectangulation with $m$ flats contains $m+1$ blocks.
\end{corollary}
\begin{proof}
From Lemma~\ref{lem:flats}, a generic $d$-rectangulation with $m$ interior flats has $2^d + 2^{d-1}m$ corners, including the $2^d$ vertices of $\outB$.
The latter contribute to one block each, while all other corners, from Lemma~\ref{lem:corner}, contribute to exactly two blocks.
Hence the total number of contributions is $2^d + 2^{d-1}m \times 2 = 2^d(m + 1)$.
Therefore, the number of blocks is $m+1$. 
\end{proof}
This generalizes the observation that a 2-rectangulation with $m$ segments contains $m+1$ blocks.

\begin{proof}[Proof of Lemma~\ref{lem:flats}]
  The statement holds for $d=2$.
  We now proceed to prove the statement for any $d\geq 3$ by induction on $d$.
  We suppose the statement, as well as Corollary~\ref{cor:numblocks}, hold in dimension $d-1$.
  
  Consider a $d$-rectangulation $\cR$.
  Let $f$ be a flat of $\cR$ contained in an $i$-plane $H$.
  The flat~$f$ is a union of $(d-1)$-boxes (facets of blocks of $\cR$) contained in $H$.
  A \term{vertex} $p$ of $f$ is a point on the boundary of $f$ that lies on $d-1$ pieces of the boundary of $f$ that are orthogonal to each of the $d-1$ directions $\bej,j\not=i$. 
  By convexity of the blocks of $\cR$, each of these pieces is part of a flat containing $p$ that extends in both directions along $\bei$ and across $H$.
  Let us intersect $\cR$ with a small box $\tau$ surrounding $p$, in such a way that $\tau$ does not intersect any other flats than the ones containing $p$.
  Consider the $(d-1)$-rectangulation obtained by intersecting $\cR\cap \tau$ with an $i$-plane at a small distance from $H$. It is generic by Lemma~\ref{lem:section}. 
  Since $p$ is contained in $d-1$ flats crossing $H$, this $(d-1)$-rectangulation has $d-1$ flats.
  From Corollary~\ref{cor:numblocks} in dimension $d-1$, we have that this rectangulation has $d$ blocks.
  Hence there are $d$ blocks containing $p$, the interior of which either lie on that side of $H$, or intersect~$H$.
  From the genericity of $\cR$, there can be at most one other block $B$ containing $p$ whose interior is fully contained in the other side of $H$.
  The block $B$ is the only block on that side of $H$ that has a facet on $H$ containing $p$.
  Hence $p$ must be a corner of $B$.
  Therefore all vertices of flats are corners.
  
  Lemma~\ref{lem:corner} describes the unique way, up to symmetries, in which flats can touch around a corner.
  From this description, we observe that there is a unique flat that has this corner as vertex, and that this vertex is convex.
  Therefore, all the flats only have convex vertices, hence must be $(d-1)$-dimensional boxes.

  To show that the flats are interior-disjoint, suppose for contradiction that two flats, respectively orthogonal to $\bei$ and $\bej$ with $i\not= j$, contain a point $p$ in the intersection of their interiors.
  This intersection is an open $(d-2)$-dimensional box, hence $p$ can always be chosen so that it does not share any coordinate with any other facet of a block.
  By considering the plane parallel to $\bei$ and $\bej$ containing $p$, we can therefore find a two-dimensional section where $p$ is contained in four rectangles.
  This is in contradiction with Lemma~\ref{lem:section}, which says that such a section must be generic.
\end{proof}

Flats are shown in distinct colors in Figures~\ref{fig:example} and~\ref{fig:generic}.
In the left example of Figure~\ref{fig:generic}, two flats intersect, something that from Lemma~\ref{lem:flats} does not happen in generic $3$-rectangulations.
In the right example, the flats are L-shaped, something that also does not happen in generic $3$-rectangulations, again from Lemma~\ref{lem:flats}. 

\paragraph{The touching graph on flats}

For flats $F$ and $F'$ of a generic $d$-rectangulation $\cR$ we say that $F$ and $F'$ \term{touch} if they have a $d-2$ dimensional intersection.
If  $F$ and $F'$  touch, then $F\cap F'$ is part of the boundary of one of them, say of $F$.
In that case, the interior of $F\cap F'$ is contained in $F'$. 
Indeed, we can consider the union of the blocks having a facet in $F'$ and lying on the same side as $F$, and observe that $F'$ must be bounded on all $2(d-1)$ sides by either other flats or a facet of $\outB$, which $F$ cannot intersect.

We write $F\to F'$ if $F\cap F'$ is a $(d-2)$-dimensional box which is part of the boundary of $F$.
If two flats $F$, $F'$ touch, then either $F\to F'$ or $F'\to F$.
The \term{arrow relation} $\to$ yields a directed graph whose vertices are the flats of $\cR$.
We refer to this graph as the \term{touching graph} of $\cR$. 
The orientations of flats yield a $d$-coloring of the touching graph. 

The touching graph of a 2-rectangulation is the underlying 2-orientation of the separating decomposition (see Figure~\ref{fig:weak-bijectio}). 
The edge coloring of the separating decomposition additionally encodes sidedness of the touching. 
The touching graph of a $d$-rectangulation has $2d$ outer vertices corresponding to the facets of the outer box, and every inner vertex has outdegree $2d-2$. 
Touching graphs for $d=3$ have been characterized by Felsner, Knauer, and Ueckerdt~\cite{FKU25}.
From Lemma~\ref{lem:corner} we obtain that the arrow relation restricted to the flats incident to an interior corner of $\cR$ is a transitive tournament.

\paragraph{Block deletion}

We close this section with the \term{block deletion} lemma. 
In dimension $d=2$, block deletion was introduced by Ackerman, Barequet and Pinter~\cite{ABP06}.

Let $c$ be a corner of the outer box $\cB$ of a rectangulation $\cR$ with $n>1$ blocks, and $B$ be the block of $\cR$ containing $c$.
We now show there is a unique facet $F$ of $B$ which is also a flat of $\cR$. 
We call $F$ a \term{shifting facet} of $B$.

\begin{lemma}\label{lem:block-del}
  Consider a generic $d$-rectangulation $\cR$ of a box $\outB$, a corner $c$ of $\outB$, and the unique block $B$ of $\cR$ containing $c$.
  Then $B$ has a unique shifting facet.
\end{lemma}
\begin{proof}
    The block $B$ has a unique opposite corner $\barc$ which is not on a common facet with~$c$.
    Restricted to the flats incident to $\barc$ the arrow relation is a transitive tournament (if $\barc$ is incident to facets of $\cB$ we extend the arrow relation in a consistent way).
    Let $F$ be the unique source of the tournament.
    Hence $F$ has $d-1$ arrows towards flats containing $\barc$.
    The flat $F$ also has $d-1$ other arrows towards the facets of $\outB$ containing $c$, except the one parallel to $F$.
    So this accounts for $d-1$ more arrows, for a total of $2(d-1)$.
    This completely determines the boundary of $F$ and shows that $F$ is indeed a facet of $B$.

    For the uniqueness, note that $F$ is blocking every other flat containing $\barc$ from being shifted towards the interior of $B$.
\end{proof}

The facet $F$ can be shifted towards $c$, while all the flats $F'$ with $F'\to F$ are enlarged to preserve the touching with $F$.
Eventually, when $F$ reaches a facet of $\cB$, the block $B$ disappears. 
Note that the uniqueness of the shifting facet implies that the block occupying corner~$c$ after the deletion is also unique. 
Hence, after specifying a corner $c$ we obtain a unique total ordering of the blocks of a rectangulation, obtained by iterating the block deletion procedure. 
In two dimensions, these orderings can be used to define the Baxter permutation of a rectangulation.
In higher dimensions, it is possible to associate several permutations to a rectangulation.
Bonichon, Muller, and Tanasa~\cite{BMT26} use this for a bijection between a class of $d$-permutations and $2^{d-1}$-floorplans.
They also use it to describe a generating tree on generic $d$-floorplans. 
\subsection{Equivalence of definitions}
\label{subsec:equivalence}

We now show that our definition of generic $d$-rectangulations is equivalent to the definition of \term{generic $d$-floorplans} of Bonichon, Muller, and Tanasa~\cite{BMT26}.
A $d$-rectangulation is said to be a generic $d$-floorplan if the following two properties hold:
\begin{description}
\item[Convexity:] Flats are $(d-1)$-dimensional boxes.
\item[Tatami condition:] Flats are pairwise interior-disjoint.
\end{description}

Lemma~\ref{lem:flats} states that every generic $d$-rectangulation is a generic $d$-floorplan.
We will now show that the converse holds, hence that the two definitions are equivalent.
Bonichon et al.~\cite{BMT26} proved the analogue of our Lemma~\ref{lem:block-del} for generic $d$-floorplans, with a similar proof involving the touch relation between flats.
\begin{lemma}[\cite{BMT26}, Lemma 2.2]
  \label{lem:shifting}
  Consider a generic $d$-floorplan $\cR$ of a box $\outB$, a corner $c$ of $\outB$, and the unique block $B$ of $\cR$ containing $c$.
  Then $B$ has a unique shifting facet.
\end{lemma}
This allows the definition of the block deletion procedure.
A block deletion removes exactly one block and one flat, hence combined with the observation that a generic $d$-floorplan without any flat consists of a single block, it directly yields the following corollary, the analogue of corollary~\ref{cor:numblocks} for generic $d$-floorplans.
\begin{corollary}
  \label{cor:count}
  A generic $d$-floorplan with $m$ flats contains $m+1$ blocks.
\end{corollary}
Using Corollary~\ref{cor:count}, it is not difficult to prove that the two definitions are equivalent.
\begin{lemma}
A $d$-rectangulation $\cR$ is generic if and only if it is a generic $d$-floorplan.
\end{lemma}
\begin{proof}
  One direction is given by Lemma~\ref{lem:flats}.
  It remains to prove that in a generic $d$-floorplan, any point lying on an $i$-dimensional face of $\outB$ is contained in at most $i+1$ blocks of $\cR$.
  It is enough to consider a point $p$ in the interior of $\outB$ and prove that it is contained in at most $d+1$ blocks of $\cR$.
  Indeed, if $p$ is contained in an $i$-dimensional face of $\outB$, we can consider the corresponding $i$-rectangulation, which is also a generic $i$-floorplan,
  since both convexity and the tatami condition hold.

  Let us intersect $\cR$ with a small box $\tau$ surrounding $p$, in such a way that $\tau$ does not intersect any other flat than the ones containing $p$.
  This intersection is a generic $d$-floorplan, since both conditions on the flats still hold.
  By definition, it is also composed of at most $d$ flats, since there can be only one flat orthogonal to each of the $d$ axes.
  Hence by Corollary~\ref{cor:count}, it contains at most $d+1$ blocks.
  Therefore $p$ cannot be contained in more than $d+1$ blocks, as claimed.
\end{proof}

\section{Weak equivalence}
\label{sec:equivalence}

Generalizing the notion of weak equivalence in dimension $d=2$ Bonichon, Muller, and Tanasa~\cite[Definition 9]{BMT26} define \term{weak equivalence} of $d$-rectangulations in terms of predecessor relations for blocks. 
We recall this definition and provide natural equivalent definitions of weak equivalence.

\subsection{Weak equivalence via predecessor relations}

Weak equivalence can be defined via a generalization of the weak and strong posets~\cite{MR4882078} to the $d$-dimensional case.
We reuse the notations of Bonichon et al.~\cite{BMT26}.
Let us consider a \term{$j$-predecessor relation} for some $j\in [d]$, where a block~$A$ is a $j$-predecessor of a block $B$ if there exists a $j$-flat $f$ whose $j$-coordinate is the maximum coordinate of $A$ and the minimum coordinate of $B$, and both $A$ and $B$ have a facet lying in $f$.
We denote by $\preceq_j$ the transitive and reflexive closure of the $j$-predecessor relation.
We can observe that for each $j$, this relation is a partial order.

\begin{quote}
Two generic $d$-rectangulations $\cR$ and $\cR'$ are now said to be \term{weakly equivalent} if there exists a labeling of their blocks such that the partial orders $\preceq_j$ are the same for all $j\in [d]$.
\end{quote}

\subsection{Weak equivalence via flat shifts}

An alternative definition of this equivalence relation is via local geometric changes called \term{flat shifts}.
Let $f$ be an $i$-flat with $i$-coordinate $t$, and suppose that $h\in\mathbb{R}$ is chosen such that the blocks with a facet in $f$ have length at least $h$ in the direction of $\bei$.
Then for each $\varepsilon \in (-h,h)$, we can shift $f$ in direction of $\bei$ until it lies in the plane of $i$-coordinate $t+\varepsilon$.
While shifting $f$, we enlarge the blocks on one side and shrink the blocks on the other side, so that throughout we maintain a $d$-rectangulation.
Note that during the shifting process it may happen that two $i$-flats become coplanar and intersect; $\varepsilon$ should be chosen generically to avoid this in the final position.

\begin{lemma}
Two generic $d$-rectangulations $\cR_1$ and $\cR_2$ are weakly equivalent if and only if there exists a labeling of their flats such that $\cR_2$ can be obtained from~$\cR_1$ by a sequence of flat shifts.
\end{lemma}
\begin{proof}
Flat shifts clearly preserve the partial orders $\preceq_j$. Hence, if $\cR_2$ can be obtained from~$\cR_1$ by a sequence of flat shifts, then they are weakly equivalent. 

Conversely, we can proceed by induction on $n$ to show that two weakly equivalent $d$-rectangulations $\cR_1$ and $\cR_2$ of size $n$ are related by a sequence of flat shifts. For $n=1$ this clearly holds. For $n\geq 2$, let $\cR_1'$ and $\cR_2'$  
be respectively the $d$-rectangulation of size $n-1$ obtained from $\cR_1$ and from  $\cR_2$ by a block deletion related to the base corner $c$ (the corner where the flats $\{x_j=0\}$ meet). Let $f_1$ (resp. $f_2$) be the shifting facet in $\cR_1$ (resp. $\cR_2$), and let $j\in[d]$ be its direction. Let $f_1'$ (resp. $f_2'$) be the part of the boundary flat $\{x_j=0\}$ of $\cR_1'$ (resp. $\cR_2'$) where $f_1$ (resp. $f_2$) has been pushed to. 
Since $\cR_1'$ and $\cR_2'$ are weakly equivalent, by induction on $n$ there exists a sequence
$\cR(0)=\cR_1',\ldots,\cR(k)=\cR_2'$ such that~$\cR(i)$ is obtained from $\cR(i-1)$ by shifting a flat, for $i\in[k]$. Thus, by projection, along the way~$f_2'$ is obtained from $f_1'$ by a sequence of flat shifts; we let $f(i)$ be the state of it in $\cR(i)$.  
Let~$h$ be the smallest $x_j$-coordinate over the interior 
$j$-flats of $\cR_1,\cR_2,\cR(0),\ldots,\cR(k)$, and let $\epsilon\in(0,h)$. 
For $0\leq i\leq k$ let $\cR^\epsilon(i)$ be $\cR(i)$ where $f(i)$ is thickened by $[0,\epsilon]$ in direction~$x_j$.  
Clearly for $i\in[k]$ the flat shift from $\cR(i-1)$ to $\cR(i)$ lifts to a flat shift from~$\cR^\epsilon(i-1)$ to~$\cR^\epsilon(i)$. Moreover, 
$\cR_1$ (resp. $\cR_2$) is obtained from $\cR^\epsilon(0)$ (resp. from $\cR^\epsilon(k)$) by shifting the flat   $f_1$ (resp. $f_2$). Hence, $\cR_2$ is obtained from $\cR_1$ by a sequence of flat shifts.   
\end{proof}

 It is important to note that weak equivalence does not preserve adjacencies between the blocks, in the sense that two blocks may have a common boundary point in one representative of the equivalence class, and not in the other.
In dimension two, \term{strong equivalence} is a refinement of weak equivalence in which adjacency between blocks is preserved.
We leave the definition of a strong equivalence relation between generic $d$-rectangulations for future work.

\subsection{Weak equivalence via the augmented touching graph}

As it turns out, already for $d=2$ the touching graph is not enough to characterize the weak equivalence class (in dimension two this is typically due to the fact that the underlying quadrangulation can have several planar embeddings). To resolve this issue, we augment the graph with the edges corresponding to the incidences between flats and blocks (on the other hand we do not have to retain the direction information of flats). 

\begin{figure}
\begin{center}
\includegraphics[width=0.8\linewidth]{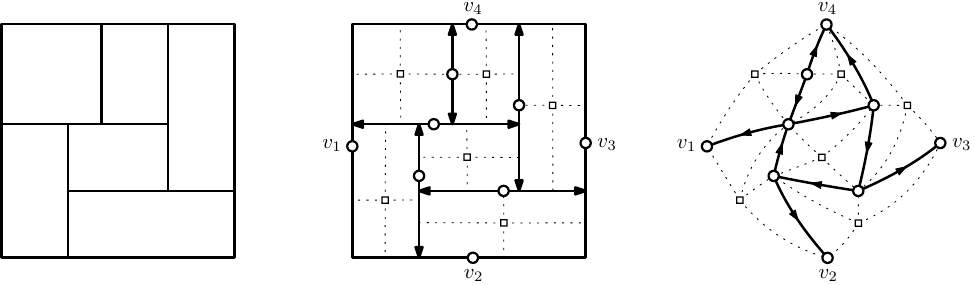}
\end{center}
\caption{A $2$-rectangulation and its augmented touching graph.}
\label{fig:touching_graph}
 \end{figure}

For $\cR$ a $d$-rectangulation, its \term{augmented touching graph} $G(\cR)$ is a partially oriented graph with two types of vertices, for flats and for blocks, defined 
as follows (see Figure~\ref{fig:touching_graph} for an example):
\begin{itemize}
\item
Round vertices are associated to flats, while square vertices are associated to blocks; round vertices associated to boundary flats are distinguished, given as an ordered list $(v_1,\ldots,v_{2d})$, such that $v_i$ and $v_{d+i}$ respectively correspond to the flats at $\{x_i=0\}$ and at $\{x_i=1\}$, for $i\in[d]$. 
\item
For each touch relation $F\to F'$ (where $F$ corresponds to an inner flat), with $v,v'$ the round vertices for $F,F'$, there is a directed edge from $v$ to $v'$. 
\item
For each pair $F,B$ where $F$ is a flat bounding a block $B$, there is an undirected edge connecting the two corresponding vertices.
\end{itemize}
Edges are thus either undirected connecting a round vertex and a square vertex, or directed 
 connecting two round vertices (in which case the origin of the edge is not distinguished). Moreover, square vertices have degree $2d$, and round undistinguished (resp. distinguished) vertices have outdegree $2(d-1)$ (resp. outdegree $0$). 

\begin{lemma}
Two $d$-rectangulations are weakly equivalent if and only if they have the same augmented touching graph. 
\end{lemma}
\begin{proof}
Flat shifts clearly preserve the augmented touching graph, hence two weakly equivalent $d$-rectangulations have the same augmented touching graph.

Conversely, let $\cR$ be a $d$-rectangulation of size $n$, and let $c$ be the boundary corner at the intersection of the flats $\{x_i=0\}$ (those associated to $(v_1,\ldots,v_d)$). If $n\geq 2$, let $\cR'$ be the $d$-rectangulation of size $n-1$ obtained by eliminating a block with the shifting facet at $c$. We are going to prove that the knowledge of $G(\cR)$ alone determines $G(\cR')$ and determines how~$\cR$ can be reconstructed from $\cR'$, which guarantees by induction that the weak equivalence type of $\cR$ is determined by $G(\cR)$. Let $v_c$ be the square vertex of $G(\cR)$ associated to the block containing $c$, it is the unique square vertex adjacent to $v_1,\ldots,v_d$. Let~$N$ be the set of undistinguished neighbors of $v_c$. 
Note that the induced subgraph of $G(\cR)$ on $N$ has to form an acyclic tournament; let $v$ be its minimum. Then the flat associated to $v$ is the shifting facet for $c$. Moreover its direction $i_0\in[d]$ can be determined from the neighborhood of $v$. Indeed $i_0$ is the unique index $i\in[d]$ such that $v$ is not adjacent to $v_i$. Then to obtain $G(\cR')$ we delete $v_c$ and its incident edges, we delete $v$ and its outgoing edges, and we redirect every incoming edge $w\to v$ into $w\to v_{i_0}$, and every undirected edge $w-v$ into $w-v_{i_0}$.     
\end{proof}

\section{Decomposition of $d$-rectangulations}
\label{sec:decomposition}

From now on, $d$-rectangulations are always assumed to be generic, unless explicitly mentioned.
We now show that all $d$-rectangulations are constructed from $2$-rectangulations using two simple operations: \term{thickening} and \term{substitution}.
This will allow us to derive generating functions for counting weak equivalence classes of $d$-rectangulations.
In what follows,~$P_i(t)$ denotes the hyperplane orthogonal to the $i$th base vector $\bei$ and whose $i$-coordinate is equal to~$t$.

\subsection{Decomposition into prime components}

We first provide a decomposition of $d$-rectangulations into prime components.
This decomposition extends a decomposition described by Felsner, Fusy, and Noy~\cite{FFN10} in the case $d=2$, where it is equivalently formulated on 2-oriented planar quadrangulations. 

The \term{substitution} of a $d$-rectangulation $\cR_I$ with $m>1$ blocks into a block $B$ of a $d$-rectangulation $\cR_O$ with $n>1$ blocks consists of plugging a representative of the equivalence class of $\cR_I$ into $B$. 
Of course we have to scale $\cR_I$ such that its bounding box has the same dimensions as $B$.
In addition we have to take a representative where the flats are shifted to a position which avoids coplanarity of flats inside and outside of~$B$.
With such a choice the result of the substitution is a generic $d$-rectangulation with $n+m-1$ blocks, which is said to \term{refine} the $d$-rectangulation $\cR_O$.
If $\cR$ is the result of a substitution, then $\cR$ is called \term{decomposable}, otherwise $\cR$ is \term{indecomposable}.

A \term{cut} in a $d$-rectangulation is an interior flat whose boundary belongs to the external box~$\outB$; a cut in direction $i$ is called an \term{$i$-cut}.
In the rectangulation of Figure~\ref{fig:example}, for instance, the middle red flat is a cut. 
A $d$-rectangulation is called \term{prime} if it has at least two blocks, has no cut, and is indecomposable. 
It is easy to see that the only indecomposable $d$-rectangulations having a cut are those with two blocks; hence a prime $d$-rectangulation can equivalently be defined as an indecomposable $d$-rectangulation with at least three blocks. 

In a $d$-rectangulation $\cR$, a \term{bounding $d$-box} is a $d$-dimensional box $B=\prod_{i=1}^d [a_i,A_i]$, such that the intersections $B\cap P_i(a_i)$ and  $B\cap P_i(A_i)$ are included in $i$-flats of $\cR$ for all $i\in [d]$.
A \term{proper $d$-box} is a bounding $d$-box different from the outer box $\outB$. 
A proper $d$-box is called \term{maximal} if its interior is not included in the interior of another proper $d$-box.
Since in a $d$-rectangulation with at least two blocks each block is a proper $d$-box, every block is inside a maximal proper $d$-box.  

\begin{lemma}\label{lem:partition}
  Let $\cR$ be a $d$-rectangulation with no cut and with at least two blocks.
  Then every block belongs to the interior of exactly one maximal proper $d$-box. Hence the interiors of the maximal proper $d$-boxes yield a partition of the blocks.
\end{lemma}
\begin{proof}
  For the sake of contradiction, suppose that there are two maximal proper $d$-boxes $B,B'$ whose interiors overlap.
  For $i\in [d]$, let $a_i,A_i$ be such that $B=\prod_{i=1}^d[a_i,A_i]$, and let $a_i',A_i'$ be such that $B'=\prod_{i=1}^d[a_i',A_i']$.
  Since the interiors of $B,B'$ overlap, the intervals $I_i=[a_i,A_i]$ and $I_i'=[a_i',A_i']$ overlap for all $i\in [d]$.
  Since $B\neq B'$, there exists $j\in [d]$ such that $I_j\neq I_j'$.

  First suppose that one is contained in the other, e.g. without loss of generality $a_j'\geq a_j$ and $A_j'<A_j$.
  Since $a_j<A_j'<A_j$, the genericity condition ensures that the $j$-flat that contains $B'\cap P_j(A_j')$ is inside $B$.
  This ensures that $I_i'\subseteq I_i$ for $i\neq j$.
  Thus the interior of $B$ contains the interior of $B'$, contradicting the maximality of $B'$.

  Now if none is included in the other, we can assume without loss of generality that $a_j<a_j'<A_j<A_j'$.
  By the same argument as above, the fact that $a_j<a_j'<A_j$ ensures that the $j$-flat containing $B'\cap P_j(a_j')$ is inside $B$.
  Hence $I_i'\subseteq I_i$ for $i\neq j$.
  Similarly, since $a_j'<A_j<a_j$, the $j$-flat containing $B\cap P_j(A_j)$ is inside $B'$, hence $I_i\subseteq I_i'$ for $i\neq j$.
  We conclude that $I_i=I_i'$ for $i\neq j$, so that $B\cup B'$ is a bounding $d$-box, equal to $\prod_{i<j}I_i\times [a_j,A_j']\times\prod_{i>j}I_i$.
  It cannot be the outer box $\outB$, since otherwise the $j$-flat containing $B\cap P_j(a_j')$ would form a cut for $\cR$, a contradiction.
  Hence $B\cup B'$ is a proper $d$-box, contradicting the maximality of $B$ and $B'$.
\end{proof}

\begin{figure}
\centerline{\includegraphics[width=\linewidth]{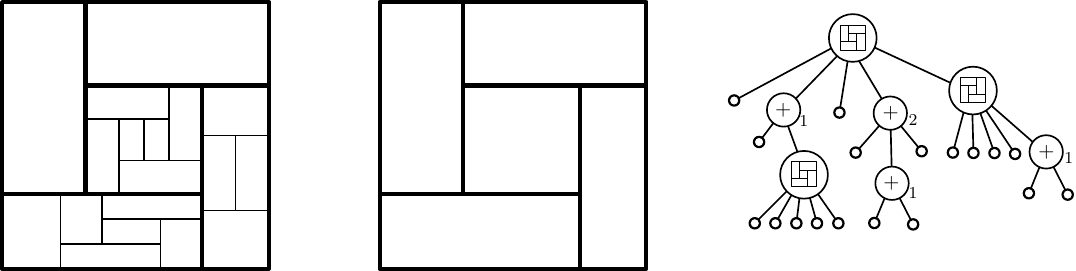}}
    \caption{A 2-rectangulation of size $18$ (left), its core (middle) which is a windmill, and its decomposition tree (right).}
    \label{fig:core}
\end{figure}

For a proper $d$-box $B$, the \term{reduction} at $B$ is the operation of deleting all flats inside $B$, making $B$ a block of the obtained $d$-rectangulation.
Given a $d$-rectangulation $\cR$ with at least two blocks and no cut, Lemma~\ref{lem:partition} allows one to perform simultaneous reduction at all maximal proper $d$-boxes, yielding a $d$-rectangulation that we call its \term{core}; see Figure~\ref{fig:core} for an example.
By definition, the core of a $d$-rectangulation is a prime $d$-rectangulation.

The core-decomposition allows us to associate to a $d$-rectangulation $\cR$ of size $n$ a \emph{decomposition tree} $\tau(\cR)$ having $n$ leaves, where each block corresponds to a leaf. We give a recursive definition as follows.    
If $\cR$ has a single block, then $\tau(\cR)$ is the tree made of a single vertex (a leaf).  
Otherwise, if $\cR$ has an $i$-cut, we consider the sequence $C_1,\ldots,C_r$ of $i$-cuts of $\cR$ (by increasing $x_i$-coordinate), and extend it by $C_0$ and $C_{r+1}$ the boundary $i$-facets at $\{x_i=0\}$ and $\{x_i=1\}$. For $1\leq j\leq r+1$ we let $\cR_j$ be  
be the subrectangulation of~$\cR$ delimited by $C_{j-1}$ and $C_{j}$. 
Then the root-node of $\tau(R)$ is a so-called \emph{linear node}, labeled $\oplus_i$, with $r+1$ ordered children, and the subtree at the $j$th child is $\tau(\cR_j)$.  
Finally, if $\cR$ has a prime core~$\cP$, we order canonically its blocks as $b_1,\ldots,b_k$, and for $j\in[k]$ we let $\cR_j$ be the subrectangulation of $\cR$ inside $b_j$. Then the root-node $\tau(R)$ is a so-called \emph{prime node}, labeled by~$\cP$, with $k$ ordered children, where the subtree hanging from the $j$th child is $\tau(\cR_j)$ for $1\leq j\leq k$. An example with $d=2$ is shown in Figure~\ref{fig:core}. 

We note that the notion of being prime, of a prime core, of having an $i$-cut, are maintained when shifting flats. Accordingly one easily checks by induction that two $d$-rectangulations are weakly equivalent if and only if their decomposition trees are equivalent, in the sense that the underlying rooted plane tree is the same, corresponding nodes have same type (both $\oplus_i$ for the same $i$, or both prime), and corresponding prime nodes are weakly equivalent. Thus we can without ambiguity consider the decomposition tree of a weak $d$-rectangulation (the prime nodes are labeled by a weak prime $d$-rectangulation). Moreover the decomposition tree completely encodes the weak $d$-rectangulation. These decomposition trees (whose size $n$ is the number of leaves) have the following specification:
\begin{itemize}
\item
nodes are either leafs, or linear, labeled by $\oplus_i$ for $i\in[d]$, with at least two children that are ordered,
or prime, labeled by a prime weak $d$-rectangulation~$\cP$, with $\mathrm{size}(\cP)$  ordered children. 
\item
if two linear nodes $\oplus_i$ and $\oplus_j$ are adjacent, then $i\neq j$.
\end{itemize}

\subsection{Structure of prime $d$-rectangulations}

We now prove a strong structural property on prime $d$-rectangulations: they are ``thickened'' prime  $2$-rectangulations. 

The \term{thickening} of a $(d-1)$-rectangulation $\cR'$ in direction $i$ is obtained by first embedding $\RR^{d-1}$ in a $(d-1)$-dimensional subspace orthogonal to $\bei$, and then taking the Cartesian product of all boxes of $\cR'$ with a closed interval parallel to $\bei$.
In particular, each block of~$\cR$ is obtained as a Cartesian product of a block of $\cR'$ with the interval.

More generally, for $S$ a non-empty strict subset of $[d]$, with $|S|=r$, and for $\cR'$ a $(d-r)$-rectangulation, the $S$-thickening of $\cR'$ is the $d$-rectangulation $\cR$ that is obtained by first embedding $\RR^{d-r}$ in a $(d-r)$-dimensional subspace orthogonal to the directions $\{ \bei : i\in S\}$, and then taking the Cartesian product of all blocks of $\cR'$ with an $r$-dimensional box $B_S$ in the directions $\bej$ for $j\in S$.
Each block of $\cR$ is then the Cartesian product of a block of $\cR'$ with $B_S$.

\begin{theorem}\label{theo:prime_thicken}
For $d\geq 2$, a $d$-rectangulation $\cR$ is prime if and only if it is a thickened prime 2-rectangula\-tion. 
\end{theorem}
\begin{proof}
  For $d\geq 3$, let $\cR$ be a prime $d$-rectangulation of the cube $[0,1]^d$.
  We assume without loss of generality that no two flats lie in the same orthogonal hyperplane.

  We wish to show that $\cR$ is a thickened prime 2-rectangulation.
  For this purpose, let us consider a sweep of $\cR$ with a hyperplane $P_1(t)$ orthogonal to $\beone$.
  Let $L=(t_1,\ldots,t_r)$ be the ordered list of times such that $P_1(t)$ contains a 1-flat of $\cR$.
  These are to be considered as update times in the direction of $\beone$. 
  For $t\in [0,1]\setminus L$, let $\cR_t$ be the $(d-1)$-rectangulation obtained by intersecting~$\cR$ with $P_1(t)$.
  According to Lemma~\ref{lem:section}, $\cR_t$ is generic.
  For $j\in [r]$, let~$\cR^-(j)$ be~$\cR_t$ for $t$ just before $t_j$.
  Similarly, let $\cR^+(j)$ be~$\cR_t$ for $t$ right after $t_j$.
  Let~$B(j)$ be the 1-flat in $P_1(t_j)$.
  Clearly $\cR^+(j)$ is obtained from $\cR^-(j)$ by deleting the $(d-1)$-rectangulation inside $B(j)$, and replacing it by another $(d-1)$-rectangulation (these two rectangulations may be empty).
  Note that $B(j)$ cannot be the whole $(d-1)$-box $[0,1]^{d-1}$, otherwise the flat would be a $1$-cut of $\cR$.
  Hence $B(j)$ is a proper $(d-1)$-box.
  Also note that the rectangulation~$\cR_0$ has at least two blocks, otherwise $\cR$ would have a $1$-cut at~$P_1(t_1)$.
  The operation of replacing $\cR^-(j)$ by $\cR^+(j)$ is called an \term{update}.

  We consider two cases, depending on whether $\cR_0$ has a cut.

  Let us first suppose that $\cR_0$ has no cut.
  Then by Lemma~\ref{lem:partition} it has a core~$\cP$.
  The only proper $(d-1)$-boxes of the core~$\cP$ are the blocks of~$\cP$.
  Hence, the updates 
  preserve the core, and~$\cP$ is the core of~$\cR_t$ for all $t\in[0,1]\setminus L$.
  Letting $\cR'$ be the 1-thickening of~$\cP$, we conclude that $\cR$ refines~$\cR'$. However, since $\cR$ is prime, it cannot refine another $d$-rectangulation with at least two blocks.
  Hence we must have $\cR=\cR'$.
  Now $\cR'$ is a thickened~$\cP$, and by induction~$\cP$ is a thickened prime 2-rectangulation.
  Hence $\cR$ is a thickened prime 2-rectangulation.

  Suppose now that $\cR_0$ has a cut, say, without loss of generality, a 2-cut (in direction~$\betwo$). There are two kinds of update for $j\in[r]$: 
  (i) those preserving the set of 2-cuts, hence such that neither $\cR^-(j)$ nor $\cR^+(j)$ has a 2-cut inside $B(j)$, 
  (ii) otherwise $\cR^-(j)$ or $\cR^+(j)$ has a 2-cut inside $B(j)$. 
  Note that in case (ii) $B(j)$ has to cover $[0,1]$ in all directions $\bei$ for $i\in \{3,\ldots,d\}$, but cannot cover $[0,1]$ in direction~$\betwo$, otherwise $\cR$ would have a 1-cut at $\{x_1=t_j\}$.   
  Hence, in case (ii), at least one of the two boundaries of $B(j)$ in direction $e_2$ forms a 2-cut, so that the set of 2-cuts of $\cR_t$ has to remain non-empty all along (for $t$ from $0$ to $1$).
  
  For $t\in[0,1]\setminus L$ we let $\cC_t$ be the subrectangulation of $\cR_t$ made of the 2-cuts.
  Letting $S=\{3,\ldots ,d\}$, note that~$\cC_t$ is the $S$-thickening of a 1-dimensional rectangulation $\cO_t$.
  With similar notation as above, we let $\cO^-(j)$ be $\cO(t)$ for~$t$ just before~$t_j$, and $\cO^+(j)$ be $\cO(t)$ for~$t$ right after~$t_j$.
  Note that updates of type (i) do not change $\cO_t$.
  On the other hand, updates of type (ii) change~$\cO_t$ as follows, for $j\in [r]$:
  letting $[a,b]$ be the interval covered by $B(j)$ in direction~$\betwo$, the 1-rectangulation~$\cO^+(j)$ is obtained from $\cO^-(j)$ by deleting all values of $\cO^-(j)$ in $(a,b)$ and inserting a (possibly empty) set of values in $(a,b)$.
  A crucial remark here is that these updates on 1-rectangulations draw a 2-rectangulation $\tilde{\cR}$ in the plane~$\beone,\betwo$; see Figure~\ref{fig:sweeping}.
  Letting $\cR'$ be the $S$-thickening of $\tilde{\cR}$, by construction $\cR$ refines $\cR'$.
  Since~$\cR'$ has at least two blocks and $\cR$ is prime, we conclude that $\cR=\cR'$.
  Note that $\tilde{\cR}$ has no cut (otherwise $\cR$ would have a cut), and is indecomposable (otherwise~$\cR$ would be decomposable).
  Hence $\tilde{\cR}$ is a prime 2-rectangulation. 

\begin{figure}
    \centerline{\includegraphics[width=\linewidth]{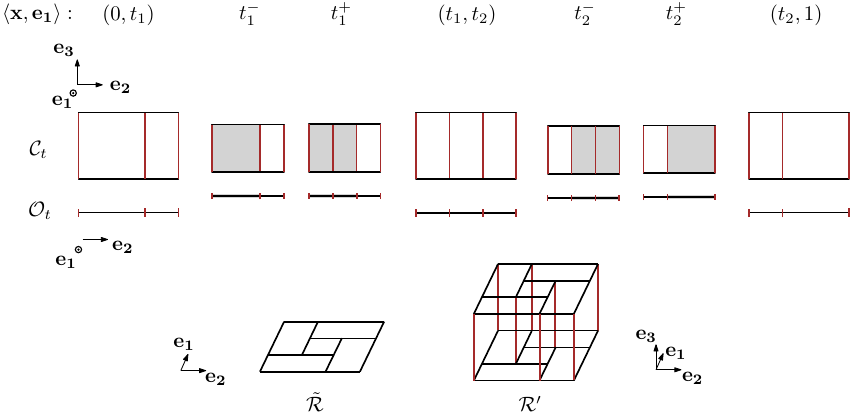}}
    \caption{Situation in the proof of Theorem~\ref{theo:prime_thicken},
    in the case where $\cR_0$ has a 2-cut.}
    \label{fig:sweeping}
\end{figure}

Conversely, a $d$-rectangulation $\cR$  obtained as a thickened prime 2-rectangulation~$\cP$ is necessarily prime; indeed the existence of a cut in $\cR$ would imply the existence of a cut in~$\cP$, and similarly if $\cR$ strictly refines a $d$-rectangulation $\cR'$, then $\cR'$ has to be the thickening of a 2-rectangulation that is strictly refined by~$\cP$.  
\end{proof}

\begin{remark}
Ackerman shows in his thesis~\cite[Sec.~3.3.2]{AckermanPhD} that any non-trivial (i.e., with at least two blocks) 3-rectangulation $\cR$ refines a non-trivial 3-rectangulation $\cR'$ that is thickened in some direction among $x,y,z$; 
he calls it an \emph{extrusion} in the given direction (when $\cR$ has a cut it is an extrusion in two directions). 
His proof method is by induction on the size $n$, showing that a block insertion (inverse operation of a block deletion) maintains the property of being an extrusion. This directly implies that a prime 3-rectangulation is a thickened 2-rectangulation. 
Conversely, our results also imply that any non-trivial 3-rectangulation $\cR$ is an extrusion in a direction: indeed it clearly holds if $\cR$ has a cut, and also if $\cR$ has a prime core, by Theorem~\ref{theo:prime_thicken}. More generally our results show that for $d\geq 3$ any non-trivial $d$-rectangulation forms an extrusion: in $d-2$ directions if it has a prime core, and in $d-1$ directions if it has a cut. 
\end{remark}

Note that Theorem~\ref{theo:prime_thicken} has the following consequence on the decomposition tree $\tau(R)$ of a weak $d$-rectangulation: the prime nodes can be labeled by a weak prime $2$-rectangulation~$\cP$ and a pair $i<j$ of indices in $[d]$, meaning that the prime $d$-rectangulation at the node is~$\cP$ thickened in the directions of indices different from $i$ and $j$. 

\begin{corollary}\label{coro:all_directions}
For $d\geq 3$, a $d$-rectangulation $\cR$ with at least one flat in all directions is decomposable.
\end{corollary}
\begin{proof}
  Clearly $\cR$ must have at least three blocks, and cannot be prime according to Theorem~\ref{theo:prime_thicken}.
  Hence, $\cR$ is decomposable. 
\end{proof}

\begin{remark}
Corollary~\ref{coro:all_directions} was established in~\cite[Prop.9]{FKU25} for $d=3$ via a different (and not fully convincing) proof.
\end{remark}

Corollary~\ref{coro:all_directions} is not only a consequence of Theorem~\ref{theo:prime_thicken}, but is essentially an equivalent statement. 
This relies on the following fact:

\begin{fact*} A $d$-rectangulation $\cR$ is thickened in direction $i$ if and only if it has no  $i$-flat.
\end{fact*}

\begin{proof}
If $\cR$ is thickened in direction $i$ then it clearly has no $i$-flat. And conversely, if $\cR$ has no $i$-flat, then 
with the terminology in the proof of Theorem~\ref{theo:prime_thicken}, 
the list of update times in direction $i$ is empty. Hence, letting $\cR_t$ be the $(d-1)$-rectangulation made by intersecting $\cR$ with $P_i(t)$, we have that $\cR_t=\cR_0$ 
 for $t\in[0,1]$, so that $\cR$ is $\cR_0$ thickened in direction $i$.
 \end{proof}
 Thus, the property stated in Corollary~\ref{coro:all_directions} implies that for $d\geq 3$ every prime $d$-rectangulation is thickened in a direction (which is the more difficult part of Theorem~\ref{theo:prime_thicken}).  

We now comment on how Theorem~\ref{theo:prime_thicken} translates to a statement on $d$-permutations. 
As already mentioned, a well-known bijection~\cite{ABP06}  maps weak 2-rectangulations to Baxter permutations, those permutations avoiding the vincular patterns $\{2\underline{41}3, 3\underline{14}2\}$. The bijection has recently been extended to $d$-permutations, where a $d$-permutation of size~$n$ is given by a $(d-1)$-tuple of permutations of size $n$, or equivalently by a set of~$n$ points in $[n]^d$ such that exactly one point belongs to $\{x_j=i\}$ for $j\in[d]$ and $i\in [n]$. 
For $d\geq 3$, the extended bijection~\cite{BMT26} maps weak $2^{d-1}$-rectangulations to so-called \term{sub-Baxter} $d$-permutations, i.e., $d$-permutations avoiding the vincular patterns $\{ 2\underline{41}3, 3\underline{14}2\}$ in any 2-dimensional projection, and avoiding the 3-dimensional pattern $(213,132)$ (and its symmetric versions) in any 3-dimensional projection. A $d$-permutation is called \term{prime} if it has size at least $3$ and contains no strict subset of points whose projection along any coordinate forms an interval. 
The bijection of~\cite{BMT26} has the property that, for $n\geq 3$, the $2^{d-1}$-rectangulations of size $n$ that are indecomposable (i.e., prime) correspond to the sub-Baxter $d$-permutations of size $n$ that are prime.  
Moreover, identifying (e.g. via bit decomposition) an index $i\in [2^{d-1}]$ to a sequence $s=(s_1,\ldots,s_{d})$ of $d$ signs in $\pm$ starting with $+$, the bijection has the property that there exists an interior $i$-flat in the $2^{d-1}$-rectangulation if and only if the corresponding $d$-permutation contains the pattern of size $2$ given by $s$ (i.e., existence of two points $p,p'$ such that $\mathrm{sign}(x_j(p')-x_j(p))=s_j$ for $j\in [d]$). Hence, the result of Theorem~\ref{theo:prime_thicken} translates as follows on $d$-permutations: 
\begin{corollary}
A prime sub-Baxter $d$-permutation contains exactly two patterns of size $2$ among the $2^{d-1}$ possible patterns of size $2$.    
\end{corollary}

\subsection{Operads on $d$-rectangulations}

Before proceeding with the application of the above results to counting weak equivalence classes of generic $d$-rectangulations, we briefly explain how the substitution operation provides us an \term{operad} on those.

A set-theoretic symmetric operad is a collection of sets $\{\cP (n)\}$ for $n\in\mathbb{N}$, with a right action of the permutation group $S_n$, together with \term{composition maps} of the form:
\[
\circ_i : \cP (n) \times \cP (m) \to \cP (n + m - 1), 
\]
with $i\in [n]$, that satisfy the following axioms for any $(A, B, C)\in \cP(\ell)\times \cP (m)\times \cP(n)$:
\begin{description}
    \item[parallel axiom:] $(A \circ_i B) \circ_{j+m-1} C = (A \circ_j C) \circ_i B$ for every $1\leq i\leq j\leq \ell$.
    \item[sequential axiom:] $A \circ_i (B \circ_j C) = (A \circ_i B) \circ_{j+i-1} C$ for every $1\leq i\leq \ell$, $1\leq j\leq m$. 
\end{description}

It is not difficult to check that the substitution $\circ_i$ of a $d$-rectangulation with $m$ blocks in the $i$th block of a $d$-rectangulation with $n$ blocks, up to weak equivalence, obeys the parallel and sequential axioms.
We also have the existence of a unit satisfying $A\circ_i 1 = A$ and  $1\circ_i A = A$, which is the empty rectangulation.
The substitution operation therefore defines an operad on the weak equivalence classes of $d$-rectangulations.

For $d=2$, for instance, we define~$\cP(n)$ as the set of 2-rectangulations with $n$ blocks. We have in particular~$\cP(1) =\{ \square\}$ and~$\cP (2) = \{
\boxvert ,\boxminus \}$. We can define the operad $\mathsf{Rect}$, satisfying the relations $\boxminus\circ_1\boxminus = \boxminus\circ_2\boxminus$ and $\boxvert\circ_1\boxvert = \boxvert\circ_2\boxvert$.
One can show that there are no other relations between the indecomposables of $\mathsf{Rect}$, and conclude that $\mathsf{Rect}$ is isomorphic to the free join of two associative operads and the free operad on the prime rectangulations.

These definitions may provide a framework for the definition of the decomposition tree as well as the generating functions for weak equivalence classes of rectangulations. 
We do not pursue this here, and refer to Chapoton~\cite{MR2461995} and M\'endez~\cite{MR3308919} for introductions to the combinatorial aspects of operads, with detailed definitions.

\section{Counting}
\label{sec:counting}

We now proceed with results on the number of weak equivalence classes of generic $d$-rectangulations.
In this section, we will refer to such an equivalence class simply as a $d$-rectangulation.

\subsection{Exact enumeration of $d$-rectangulations}

\begin{lemma}\label{lem:Fd_Gd}
  For $d\geq 2$, we let $F_d(t)$ be the generating function of $d$-rectangulations, and $G_d(t)$ the generating function of prime $d$-rectangulations, both with respect to the number of blocks.
  Then
\begin{equation}\label{eq:univ}
F_d(t)=t+d\frac{F_d(t)^2}{1+F_d(t)}+G_d(F_d(t)).
\end{equation}
If moreover every $i$-flat is given weight $x_i$ (for $i\in [d]$) in both $F_d(t)\equiv F_d(t;x_1,\ldots,x_d)$ and $G_d(t)\equiv G_d(t;x_1,\ldots,x_d)$, then the equation lifts to
\begin{equation}\label{eq:multiv}
F_d(t)=t+\sum_{i=1}^d\frac{x_iF_d(t)^2}{1+x_iF_d(t)}+G_d(F_d(t)).
\end{equation}
\end{lemma}
\begin{proof}

Let $\cbH_d$ be the family of $d$-rectangulations that have at least two blocks and no cut. 
For $\cR\in\cbH_d$, let~$\cP$ be the prime core of $\cR$. Then $\cR$ is equal to ~$\cP$ where in every block a certain $d$-rectangulation is inserted. 
Conversely, for~$\cP$ a prime $d$-rectangulation, if one independently substitutes every block of~$\cP$ by a $d$-rectangulation, then one obtains a $d$-rectangulation $\cR$, and clearly ~$\cP$ is its core. Hence the generating function $H_d(t)$ of $\cbH_d$ satisfies $H_d(t)=G_d(F_d(t))$. Note also that $F_d(t)-t-H_d(t)$ is the generating function of $d$-rectangulations having a cut.   
For $i\in [d]$, let $S_{d,i}(t)$ be the generating function of $d$-rectangulations that have a cut in direction $i$ (in which case it cannot have a cut in another direction). Thus $S_{d}(t):=\sum_{i=1}^dS_{d,i}(t)$ is the generating function of $d$-rectangulations having a cut.  
For a $d$-rectangulation with an $i$-cut, select the $i$-cut $C$ in the $i$-plane $P_i(x)$ of smallest $x$ among $i$-cuts. 
By cutting according to $C$ we obtain
\[
S_{d,i}(t)=x_i(F_d(t)-S_{d,i}(t))F_d(t),
\]
so that $S_{d,i}(t)=\frac{x_iF_d(t)^2}{1+x_iF_d(t)}$.
\end{proof}

Note that~\eqref{eq:multiv} for $d$ is consistent with~\eqref{eq:multiv} for any $d'>d$ upon setting 
$x_i=0$ for $i>d$. The case $d=2$ of~\eqref{eq:multiv} was proved in~\cite{FFN10} in the equivalent setting of 2-oriented simple quadrangulations, it relies on a decomposition due to Mullin and Schellenberg for extracting an irreducible core in simple quadrangulations~\cite{MS68}.  
For $d=2$, since $F_2(t)$ is the known series of Baxter numbers, Lemma~\ref{lem:Fd_Gd} gives an (implicit) expression for the generating function $G_2(t)$, which can be used both for exact and asymptotic enumeration~\cite{FFN10}. Regarding exact enumeration, in the univariate case, given the expansion (Baxter numbers)

{\footnotesize
\[
F_2(t)=t +2 t^{2}+6 t^{3}+22 t^{4}+92 t^{5}+422 t^{6}+2074 t^{7}+10754 t^{8}+58202 t^{9}+326240 t^{10}+1882960 t^{11}+\cdots
\]}

\noindent
one extracts
\[
G_2(t)=2 t^{5}+12 t^{7}+24 t^{8}+116 t^{9}+418 t^{10}+1722 t^{11}+\cdots
\]
Similarly, in the weighted case, given the expansion
{\scriptsize
\begin{align*}
F_2(t;x,y)=&\ t +\left(x +y \right) t^{2}+\left(x^{2}+4 x y +y^{2}\right) t^{3}+\left(x^{3}+10 x^{2} y +10 x \,y^{2}+y^{3}\right) t^{4}+\left(x^{4}+20 x^{3} y +50 y^{2} x^{2}+20 x \,y^{3}+y^{4}\right) t^{5}\\
&+\left(x^{5}\!+\!35 x^{4} y\!+\!175 x^{3} y^{2}\!+\!175 x^{2} y^{3}\!+\!35 x \,y^{4}\!+\!y^{5}\right) t^{6}+\left(x^{6}\!+\!56 x^{5} y\! +\!490 x^{4} y^{2}\!+\!980 y^{3} x^{3}\!+\!490 x^{2} y^{4}\!+\!56 x \,y^{5}\!+\!y^{6}\right) t^{7}\\
&+\left(x^{7}+84 x^{6} y +1176 x^{5} y^{2}+4116 x^{4} y^{3}+4116 x^{3} y^{4}+1176 x^{2} y^{5}+84 x \,y^{6}+y^{7}\right) t^{8}\\
&+\left(x^{8}+120 x^{7} y +2520 x^{6} y^{2}+14112 x^{5} y^{3}+24696 y^{4} x^{4}+14112 x^{3} y^{5}+2520 x^{2} y^{6}+120 x \,y^{7}+y^{8}\right) t^{9}+\cdots\\
\end{align*}
} one extracts 
\[
G_2(t;x,y)= 2 x^{2} y^{2} t^{5}+12 x^{3} y^{3} t^{7}+\left(12 x^{4} y^{3}+12 x^{3} y^{4}\right) t^{8}+116 x^{4} y^{4} t^{9}+\cdots
\]

For $d>2$, with the data~\cite{BMT26} giving the first coefficients of $F_d(t)$ in the univariate case, one can extract from~\eqref{eq:univ} the first coefficients of $G_d(t)$ and observe the relation $G_d(t)=\binom{d}{2}G_2(t)$, which led us to conjecture that irreducible $d$-rectangulations are thickened irreducible 2-rectangulations.
We proved it in Theorem~\ref{theo:prime_thicken}, and it immediately yields the following result:  

\begin{lemma}\label{lem:Gd_thickened}
In the univariate case, for $d\geq 2$ one has $G_d(t)=\binom{d}{2}G_2(t)$. 
In the multivariate case with weight $x_i$ for each $i$-flat, one has
\[
G_d(t;x_1,\ldots,x_d)=\sum_{1\leq i<j\leq d}G_2(t;x_i,x_j).
\] 
\end{lemma}

Combining Lemma~\ref{lem:Fd_Gd} and Lemma~\ref{lem:Gd_thickened} we obtain:

\begin{theorem}\label{theo:counting_Fd}
Let $P(t)=G_2(t)$ be the generating function of prime 2-rectangulations. Then for $d\geq 2$,
\begin{equation}\label{eq:Fd_P}
F_d(t)=t+d\frac{F_d(t)^2}{1+F_d(t)}+\binom{d}{2}\ \!P(F_d(t)).
\end{equation} 
With weight $x_i$ for each $i$-flat, letting $P(t;x,y)=G_2(t;x,y)$, the equation lifts to
\begin{equation}\label{eq:Fd_P_multivariate}
F_d(t)=t+\sum_{i=1}^d\frac{x_iF_d(t)^2}{1+x_iF_d(t)}+\sum_{1\leq i<j\leq d}P(F_d(t);x_i,x_j).
\end{equation} 
\end{theorem}

Given the power series expansion of $P(t)$ to order $n$, Theorem~\ref{theo:counting_Fd} allows to obtain the expansion of $F_d(t)$ to order $n$, in the univariate (resp. weighted) case.
For instance, for $d=3$ we get
{\footnotesize
\begin{align*}
F_3(t)=&\ t +3 t^{2}+15 t^{3}+93 t^{4}+651 t^{5}+4917 t^{6}+39111 t^{7}+322941 t^{8}+2742753 t^{9}+23812341 t^{10}\\
&+210414489\ \!t^{11}+1886358789\ \!t^{12}+17116221531\ \!t^{13}+156900657561\ \!t^{14}+1450922198319\ \! t^{15}\\
&+13519506382953\ \!t^{16}+126813100891197\ \!t^{17}+1196507650521909\ \!t^{18}+11348348510670609\ \!t^{19}\\
&+108137889150815013\ \!t^{20}+1034782198284625959\ \!t^{21}+9939681576142913943\ \!t^{22}+\cdots\\
\end{align*}
}
and
\begin{align*}
F_3(t;x,y,z)=&\ t +\left(x +y +z \right) t^{2}+\left(x^{2}+4 x y +4 x z +y^{2}+4 y z +z^{2}\right) t^{3}\\
&+\left(x^{3}+10 x^{2} y +10 x^{2} z +10 x \,y^{2}+30 x y z +10 z^{2} x +y^{3}+10 y^{2} z +10 z^{2} y +z^{3}\right) t^{4}\\
&+\left(x^{4}+20 x^{3} y +20 x^{3} z +50 y^{2} x^{2}+126 x^{2} y z +50 z^{2} x^{2}+20 x \,y^{3}+126 x \,y^{2} z\right.\\
&\ \ \ \ \  \left.+126 x y \,z^{2}+20 x \,z^{3}+y^{4}+20 y^{3} z +50 y^{2} z^{2}+20 y \,z^{3}+z^{4}\right) t^{5}+\cdots
\end{align*}

Note that one can put a further variable $u$ for the number of prime nodes in the decomposition tree. The counting series $F_d(t,u)\equiv F_d(t)$ satisfies the equation
\begin{equation}\label{eq:Fd_P_u}
F_d(t)=t+d\frac{F_d(t)^2}{1+F_d(t)}+u\binom{d}{2}\ \!P(F_d(t)).
\end{equation} 
Then $F_d(t,1)$ is the generating function of $d$-rectangulations, while $F_d(t,0)$ is the generating function of guillotine $d$-rectangulations. For instance we have the series expansion

\begin{align*}
F_3(t)=&\ t +3 t^{2}+15 t^{3}+93 t^{4}+(645+6u)\,t^{5}+(4791+126u)\,t^{6}+(37275 + 1836u)\, t^{7}\\&+(299865 + 23076u)\,t^{8}+(2474025+ 268548u +180u^2)\,t^{9}+\cdots
\end{align*}

We give next a statement on the complexity of computing the series expansion, in the univariate case.

\begin{corollary}
  For any fixed $d\geq 3$, the series expansion of $F_d(t)$ up to order $n$ can be computed in bit time complexity $\tilde{O}(n^{5/2})$.
  Moreover $F_d(t)$ is D-algebraic\footnote{A generating function $f(t)$ is called D-algebraic if there exists a non-zero polynomial $\pi(X_0,X_1,\ldots,X_r)$ such that $\pi(t,f(t),\ldots,f^{(r)}(t))=0$}. 
\end{corollary}
\begin{proof}
The starting point is to compute the series expansion of $F_2(t)$ up to order $n$. This can be done in $O(n)$ arithmetic operations on integers of size $O(n)$ thanks to the known recurrence for the Baxter coefficients $b(n)=[t^n]F_2(t)$,
\[
(n+2)(n+3)\ \!b(n) = (7n^2+7n-2)\ \!b(n-1) + 8(n-1)(n-2)\ \!b(n-2),
\]
thus with bit time complexity $\tilde{O}(n^2)$. 
Then, letting $y\to t_2(y)$ be the functional inverse of $F_2(t)$, the series expansion of $t_2(y)$ up to order $n$ can be computed using $\tilde{O}(n^{3/2})$  arithmetic operations~\cite{brent1978fast} on integers of size $O(n)$, thus giving bit time complexity $\tilde{O}(n^{5/2})$.
Then~\eqref{eq:univ} for $d=2$ ensures that $P(y)=y-t_2(y)-\frac{2y^2}{1+y}$, so that the series expansion of $P(y)$ up to order $n$ can be directly obtained from the one of $t_2(y)$. Finally~\eqref{eq:univ} ensures that $F_d(t)$ is the functional inverse of 
the series $t_d(y):=y-\frac{dy^2}{1+y}-\binom{d}{2}P(y)$, so that the series expansion of $F_d(t)$ up to order $n$ is obtained from the one of $P(y)$ in bit time complexity $\tilde{O}(n^{5/2})$.

Regarding the second statement, the recurrence for Baxter numbers ensures that $F_2(t)$ is D-finite, hence D-algebraic. Since D-algebraicity is preserved by basic operations and functional inverse, we deduce that the series $P(t)$ and then $F_d(t)$ are also D-algebraic.
\end{proof}

\begin{remark}
Another algorithm to compute $[t^n]F_d(t)$ for $d\geq 3$ is described in~\cite{BMT26}.
It implements the generating tree associated to the block deletion operation (for a fixed outer corner). However it does not seem to have  polynomial time complexity, as the generating tree has an unbounded number of parameters. 
\end{remark}

\begin{remark}
Regarding the link to permutations, the bijection of~\cite{BMT26} ensures that for $e=2^{d-1}$ the series $F_e(t)$ is also the generating function of sub-Baxter  $d$-permutations, and more generally for $2^{d-2}< e\leq 2^{d-1}$ it is the generating function of sub-Baxter  $d$-permutations  avoiding any fixed set of $2^{d-1}-e$ patterns of size $2$.
\end{remark}

\paragraph{Link to Ackerman's recurrences ($d=3$).} 
Ackerman~\cite[Sec~3.3.2]{AckermanPhD} uses his decomposition theorem ---any non-trivial 3-rectangulation is an extrusion in some direction--- to obtain a recurrence for the counting coefficients of 3-rectangulations.  
However his core-extraction is different from ours: to decompose a $3$-rectangulation  forming an $x$-extrusion (and similarly for $y,z$), he extracts the largest $x$-thickened  subrectangulation with same external box. In his case, the core can be the $x$-thickening of any 2-rectangulation with at least two blocks (not necessarily prime), whereas the 3-rectangulations substituted into its blocks are not allowed to be an $x$-extrusion. 
We now translate his recurrences into generating function equations, and show that they recover Equation~\eqref{eq:Fd_P} for $d=3$. Let $F\equiv F_3(t)$, and let $G\equiv G(t)$ be the generating function of 3-rectangulations that are extrusions in one direction (say $x$), and $H\equiv H(t)$ the generating function of 3-rectangulations that are extrusions in two direction (say $x$ and $y$). Then, by inclusion-exclusion,
\[
F=t+3G-3H.
\]
Since $H(t)$ counts 3-rectangulations with a 1-cut, we have, as above, 
\[
H=\frac{F^2}{1+F}.
\]
And the core-extraction for $x$-extrusions gives
\[
G=F_2(F-G)-(F-G),\ \ \mathrm{i.e.,}\ \ \ F=F_2(F-G).
\]
The first two equations give $G=\frac{F-t}{3}+\frac{F^2}{1+F}$, so that $F-G=\frac{t}{3}+\frac{2F}{3}-\frac{F^2}{1+F}$. Hence the third equation gives
\[
F_2^{(-1)}(F)=\frac{t}{3}+\frac{2F}{3}-\frac{F^2}{1+F}
\]
where $F_2^{(-1)}$ is the functional inverse of $F_2$. From~\eqref{eq:Fd_P} for $d=2$ we have
$F_2^{(-1)}(y)=y-\frac{2y^2}{1+y}-P(y)$, so that 
\[
F-\frac{2F^2}{1+F}-P(F)=\frac{t}{3}+\frac{2F}{3}-\frac{F^2}{1+F},
\]
which gives Equation~\eqref{eq:Fd_P} for $d=3$.

\subsection{Asymptotic enumeration of $d$-rectangulations}

Theorem~\ref{theo:counting_Fd} also allows us to obtain asymptotic  estimates for the counting coefficients, via singularity analysis methods. Recall that $[t^n]F_2(t)\sim \frac{2^5}{\pi\sqrt{3}}8^n\ \!n^{-4}$, the asymptotic estimate for Baxter numbers. As stated next, the polynomial correction $n^{-4}$ persists for $d=3$, but for $d\geq 4$ we get the polynomial correction $n^{-3/2}$ of tree-like families.

\begin{table}
\begin{tabular}{c||c|c|c|c|c|c|c|c}
$d$& 2&3&4&5&6&7&8&9\\
\hline
$c_d$& 5.8808& 5038.94 & 0.0412 & 0.0331 & 0.0272 & 0.0229 & 0.0198 & 0.0174 \\
\hline
$\gamma_d$& 8 &10.4144&14.1589& 18.1008 & 22.0732 & 26.0573 & 30.0470 & 34.0397 \\
\hline
$\overline{\gamma}_d$& 5.8284 &9.8990 &13.9282& 17.9443 & 21.9545 & 25.9615 & 29.9666 & 33.9706 \\
\end{tabular}
\caption{Values of $c_d,\gamma_d$ for $d$ up to $9$, in the asymptotic estimate $[t^n]F_d(t)\sim\ \!c_d\ \!\gamma_d\ \!^n\ \!n^{-\alpha}$, with $\alpha=4$ for $d\in\{2,3\}$ and $\alpha=3/2$ for $d\geq 4$. The large value of $c_3$ is likely related to the fact that the quantity $q_d$ of Claim~\ref{claim:qd}, where $q_d>1$ indicates a branch point, is close to $1$ (from below) for $d=3$.  
It can also be observed that $\gamma_d$ grows linearly with $d$, and indeed from~\eqref{eq:sing_Fd} and~\eqref{eq:rho_yd} it is not difficult to show that $\gamma_d\sim 4d$.
The last line shows the exponential growth $\overline{\gamma}_d<\gamma_d$ of guillotine $d$-rectangulations, which also satisfies $\overline{\gamma}_d\sim 4d$ (in the guillotine case the exponent $\alpha$ is $3/2$ for all $d\geq 2$).}
\label{table:cd}
\end{table}  

\begin{theorem}\label{theo:asympt_counting}
For $d\geq 3$ there exist explicit positive constants $c_d,\gamma_d$ such that
\begin{itemize}
  \item
  for $d=3$,
\[
[t^n]F_d(t)\sim c_3\ \!\gamma_3\ \!\!^n\ \!n^{-4}. 
\]
\item
for $d\geq 4$,
\[
[t^n]F_d(t)\sim c_d\ \!\gamma_d\ \!\!^n\ \!n^{-3/2}. 
\]
Table~\ref{table:cd} gives the evaluations of $c_d,\gamma_d$ for $d$ up to $9$.
\end{itemize}
\end{theorem}
\begin{proof}
Let $d\geq 3$. Let $\rho_d$ be the radius of convergence of $z\to F_d(z)$. By Pringsheim's theorem $\rho_d$ is the smallest positive singularity of $F_d(z)$. Given Equation~\eqref{eq:Fd_P} for $F_d(z)$, there are two possible sources for singularity\footnote{The two sources could occur simultaneously, if the branch point occurs at $\rho_P$, but this critical case will not appear here.}.
\begin{enumerate}
\item[(i):]
A branch point, i.e., $\ysing:=F_d(\rho_d)$ is solution in $(0,\rho_P)$ to the singular system
\begin{equation}\label{eq:sing_Fd}
1=Q_d(y),\ \ \mathrm{where}\ Q_d(y):=\frac{\partial}{\partial y}\Big(z+\frac{d\ \!y^2}{1+y}+\binom{d}{2}\ \!P(y)\Big)=d-\frac{d}{(1+y)^2}+\binom{d}{2}\ \!P'(y).
\end{equation}
\item[(ii):]
There is no branch point, 
i.e., $Q_d(y)\neq 1$ for all $y\in[0,\rho_P]$. Thus the first encountered source is the singularity of $P(y)$, meaning that $\ysing:=F_d(\rho_d)$ is the radius of convergence $\rho_P$ of $y\to P(y)$.
\end{enumerate}
In both cases $\rho_d$ is obtained from $\ysing$ via Equation~\eqref{eq:Fd_P}, which gives
\begin{equation}\label{eq:rho_yd}
\rho_d=\ysing-d\frac{\ysing\ \!^2}{1+\ysing}-\binom{d}{2}\ \!P(\ysing).
\end{equation}

\begin{claim}\label{claim:qd}
For $d\geq 3$, let $q_d=Q_d(\rho_P)$. If $q_d>1$ (resp. $q_d<1$) then the unique source of singularity of $F_d(t)$ is (i) (resp. is (ii)). Moreover $q_d$ is strictly increasing with $d$, with $q_3<1$ and $q_d>1$ for $d\geq 4$. 
\end{claim}
\noindent\emph{Proof of the claim.} Note that $y\to Q_d(y)$ is continuous and increasing over $[0,\rho_P]$, and $Q_d(0)=0$. Hence, if $q_d>1$, there exists $y\in(0,\rho_P)$ such that $Q_d(y)=1$. And if $q_d<1$, then there is no solution of $Q_d(y)=1$ over $[0,\rho_P]$. 
The fact that $q_d$ is increasing with $d$ follows from $q_d-q_{d-1}=1-\frac1{(1+\rho_P)^2}+(d-1)\ \!P'(\rho_P)>0$. To show the last statement it is thus enough to check that $q_3<1$ and $q_4>1$. This requires a precise evaluation of $\rho_P$ and of $P'(\rho_P)$. From the explicit expression of the Baxter numbers we obtain $F_2(1/8)\approx 0.18117$ and $F_2'(1/8)\approx 2.43456$. 
From~\cite{FFN10} we have $\rho_P=F_2(1/8)$. Moreover, for $d=2$, taking the derivative of~\eqref{eq:univ} according to $z$, evaluated at $z=1/8$, 
we obtain
\[
F_2'(1/8)=\big(1-Q_2(\rho_P)\big)^{-1}=\big(-1+\frac{2}{(1+\rho_P)^2}-P'(\rho_P)\big)^{-1},
\]  
from which we extract $P'(\rho_P)\approx 0.02276$, and obtain $q_3\approx 0.91802$ and $q_4\approx 1.26955$. \hfill$\triangle$

Consider the case $d\geq 4$. Since the source of singularity is a branch point, we have a square-root singularity~\cite[Theo.VII.3]{flajolet2009analytic}: there is a positive constant  $a_d$ such that
\[
F_d(z)=F_d(\rho_d)-a_d\sqrt{1-z/\rho_d}+O(1-z/\rho_d),
\]
valid in a $\Delta$-neighborhood\footnote{A $\Delta$-neighborhood of $\rho>0$ is of the form $\{|z-\rho|\leq \delta,\ \mathrm{arg}(z-\rho)>\phi\}$ for some $\delta>0$ and $\phi\in(0,\pi/2)$.} of $\rho_d$. Moreover, $\rho_d$ is the unique singularity of $F_d(z)$ on the circle of radius $\rho_d$. From transfer theorems~\cite[Chap.VI]{flajolet2009analytic} this gives an estimate $[z^n]F_d(z)\sim \frac{a_d}{2\sqrt{\pi}}\ \rho_d\ \!^{-n}n^{-3/2}$, provided $\rho_d$ is the unique dominant singularity. 

To prove the latter property, we note that we can rewrite~\eqref{eq:univ},  upon multiplying by $(1+F_d)$ on both sides and then subtracting $F_d\,\!\!^2$ on both sides, as
\begin{equation}
    F_d=t+t\,F_d+(d-1)F_d\,\!\!^2+(1+F_d)\,G_d(F_d).
\end{equation}
This is an equation of the form $F_d=\mathbf{H}(t,F_d)$, where $\mathbf{H}(t,y)$ is a bivariate series with nonnegative coefficients (which was not the case for the equation in the form of~\eqref{eq:univ}).  
A branch point here is due to a solution to the system 
$\{y=\mathbf{H}(t,y),\ 1=\mathbf{H}_y(t,y)\}$. By aperiodicity of $F_d(t)$, the Daffodil lemma ensures that $|F_d(z)|<F_d(\rho_d)$ for $|z|=\rho_d$ and $z\neq \rho_d$. 
Nonnegativity of the coefficients of $\mathbf{H}_y(t,y)$ ensures that $|\mathbf{H}_y(z,F_d(z))|<1$, so that there is no branch point at $z$.

 We now consider the case $d=3$. Letting $Y=1-y/\rho_P$, it is known~\cite{FFN10} that $y\to P(y)$ has a singular expansion  of the form
 \[
P(y)=P(\rho_P)+\tilde{a}_1Y+\tilde{a}_2\ \!Y^2+
a\ \!Y^3\log(Y)+O(Y^3),
 \]
valid in a $\Delta$-neighborhood of $\rho_P$, 
for some $a\approx 0.08495$. Given Equation~\ref{eq:Fd_P}, the functional inverse $z=z(y)$ of $F_3(z)$ satisfies 
\[
z(y)=y-\frac{3y}{(1+y)^2}-3P(y).
\] 
From this we deduce that $y\to z(y)$ has a singular expansion 
\[
z(y)=\rho_3+a_1\ \!\!Y+a_2\ \!\!Y^2-3a\ 
\!Y^3\log(Y)+O(Y^3),
\]
valid in a $\Delta$-neighborhood of $\rho_P$. The singular expansion of the functional inverse $z\to F_3(z)$ is then obtained via bootstrapping in the singular expansion of $z(y)$. Letting $Z=1-z/\rho_3$, one gets a singular expansion
\[
F_3(z)=\rho_P+b_1\ \!\!Z+b_2\ \!\!Y^2+b\ \!Z^3\log(Z)+O(Z^3),
\]
valid in a $\Delta$-neighborhood of $\rho_3$, with $b_1=\rho_3\rho_P/a_1$, $b_2=\rho_3\ \!^2\rho_P\ \!a_2/a_1^3$, and $b=3a\ \!\rho_P\rho_3\ \!\!^3/a_1\ \!\!^4\approx 839.82$. Moreover $\rho_3$ is the unique dominant singularity: for $|z|\leq \rho_3$ with $z\neq \rho_3$, we have by the Daffodil lemma that $|F_3(z)|<\rho_P$ hence $z$ can not be a source of singularity of type (ii); and it can neither be a source of type (i) (branch point), by the same argument as used for $d\geq 4$. 
Transfer theorems then give $[z^n]F_3(z)\sim 6b\ \!\rho_3\ \!^{-n}\ \!n^{-4}$.  
\end{proof}

Theorem~\ref{theo:asympt_counting} gives strong indications on the asymptotic behavior of a 
random $d$-rectangulation $R^d_n$ of size $n$. 
First, the saddle-point method for large powers~\cite{flajolet2009analytic,banderier2001random} should ensure that for $d\in\{2,3\}$, $R^d_n$ has a unique prime component $P^d_n$ (a thickened prime 2-rectangulation for $d=3$) of size $\Theta(n)$, called the \term{giant} prime component of $R^d_n$. More precisely $P^d_n$ should have size $\alpha_d\cdot n$ (for a computable $\alpha_d\in(0,1)$) up to Gaussian fluctuations of order $n^{1/2}$. While for $d\geq 4$, the largest prime component of $R^d_n$ should have size of the order of $\log(n)$. 
Second, denoting by $G(\cR)$ the touching graph of a $d$-rectangulation  $\cR$,  for $d\in\{2,3\}$ we expect $G(R^d_n)$ to be close to $G(P^d_n)$ in the Gromov-Hausdorff-Prokhorov sense,
and thus we expect $G(R^2_n)$ and $G(R^3_n)$ to have the same scaling limit, up to a constant factor (even for $d=2$ the existence of a scaling limit is still to be proved, some bounds have been shown on the order of magnitude of typical distances, in terms of ball growth exponents~\cite{gwynne2020mating}). On the other hand, for $d\geq 4$ we expect that the scaling limit of  $G(R^d_n)$ (with distances recaled by $\sqrt{n}$) is   the Continuum Random Tree~\cite{aldous1991continuum}.

\begin{remark}
We expect that it should be possible (though quite tedious) to extend singularity analysis to the weighted case, via the same path (from $F_2$ to $P=G_2$, then from $P$ to $F_d$) as in the univariate case\footnote{It may be more difficult to justify that  singular expansions hold in a $\Delta$-neighborhood, however this could be circumvented by pushing singular expansions to higher order and using  Darboux transfer theorems~\cite[VI.11]{flajolet2009analytic}.}. For any fixed $d$-tuple $\bx=(x_1,\ldots,x_d)$ of positive values, we expect to have an asymptotic estimate $[z^n]F_d(z;\bx)\sim c_d(\bx)\gamma_d(\bx)^n\ \!n^{-\alpha}$, with $\alpha=3/2$ or $\alpha=4$, depending whether the dominant singularity $\rho=1/\gamma_d(\bx)$ is due to a branch point in~\eqref{eq:Fd_P_multivariate}, or due to $F_d(\rho;\bx)$ being a singular point of $y\to P(y,x_i,x_j)$ for some $1\leq i<j\leq d$. We also expect that $\alpha$ is always $4$ for $d\in\{2,3\}$, but can be $4$ or $3/2$ for $d\geq 4$, with $\alpha=4$ occurring for points $\bx$ that are ``close'' to a point giving non-zero weight to only two coordinates. 
\end{remark}

\subsection{Random generation} 
We briefly discuss here how the decomposition-tree and counting results  also yield a uniform random generator $\Gamma F_d[n]$ for $d$-rectangulations of size $n$. 

A first remark is that for $d=2$ a random generator can be obtained from known bijections~\cite{dulucq1998baxter,MR2763051} with non-intersecting triples of lattice walks, and from random generators for such systems of walks~\cite{bonichon2003watermelon}. The obtained sampler $\Gamma F_2[n]$ has linear time complexity. 
One can then extract a uniform random generator $\Gamma P[n]$ for prime 2-rectangulations. It is a rejection sampler that repeats calls to $\Gamma F_2[n']$, for a well-chosen $n'$, until the generated object has a prime core $\gamma$ of size $n$; the sampler then returns $\gamma$. Singularity analysis suggests to take $n'=\lfloor \alpha n\rfloor$, for $\alpha=\rho_2 F_2'(\rho_2)/F_2(\rho_2)\approx 1.68$. With this choice the probability of success of each trial should be $\Theta(1/\sqrt{n})$; thus $\Gamma P[n]$ should have complexity $O(n^{3/2})$.   

One can then use the recursive method of sampling~\cite{flajolet1994calculus,denise1999uniform} to obtain a random generator $\Gamma F_d[n]$, which builds the decomposition-tree via the counting coefficients. Once the tree is built, for each prime node with $m$ children, one calls $\Gamma P[m]$ to choose the  prime 2-rectangulation that labels the node. We do not give a detailed discussion on complexity and possible optimisations; however, since the decomposition grammar involves a composition scheme (for prime nodes), the complexity of $\Gamma F_d[n]$ may be more than quadratic.  

 Alternatively one could build a generator for $d$-rectangulations based on Boltzmann samplers~\cite{duchon2004boltzmann}. A first step is to obtain a Boltzmann sampler $\Gamma F_2(x)$ for 2-rectangulations, which is not obvious, as the class is not specified by a grammar (the generating function is not algebraic): the most direct way may be to draw the size under the Boltzmann distribution, and then call $\Gamma F_2[m]$ at the drawn size $m$. Once a Boltzmann sampler $\Gamma F_2(x)$ for 2-rectangulations is obtained, a Boltzmann sampler $\Gamma P(x)$ for prime 2-rectangulation is given by core-extraction: one repeats calls to $\Gamma F_2(x)$ until the drawn object has a prime core $\gamma$, and one returns $\gamma$.  Then for $d\geq 3$ a Boltzmann sampler $\Gamma F_d(x)$ for $d$-rectangulation is obtained by drawing the decomposition-tree via Boltzmann branching rules governed by the generating function evaluations~\cite{duchon2004boltzmann}. Similarly a sampler $\Gamma F_d^{\bullet,r}(x)$ for objects pointed $r$ times can be obtained, by  deriving $r$ times the decomposition grammars. 
 Here if we derive $r=4$ times for $d=3$, and $r=1$ time for $d\geq 4$, the size-distribution is of \emph{flat type}, so that, taking $x=\rho_d(1-1/n)$, the number of calls to $\Gamma F_d^{\bullet,r}(x)$ is $O(1)$ for approximate-size sampling, and is $O(n)$ for exact-size sampling.

\section{Geometric representations}
\label{sec:geometry}

We now consider various constrained geometric representations of a given weak equivalence class of generic $d$-rectangulations.

\subsection{Diagonal representatives}

\begin{figure}[htb]
    \centerline{\input{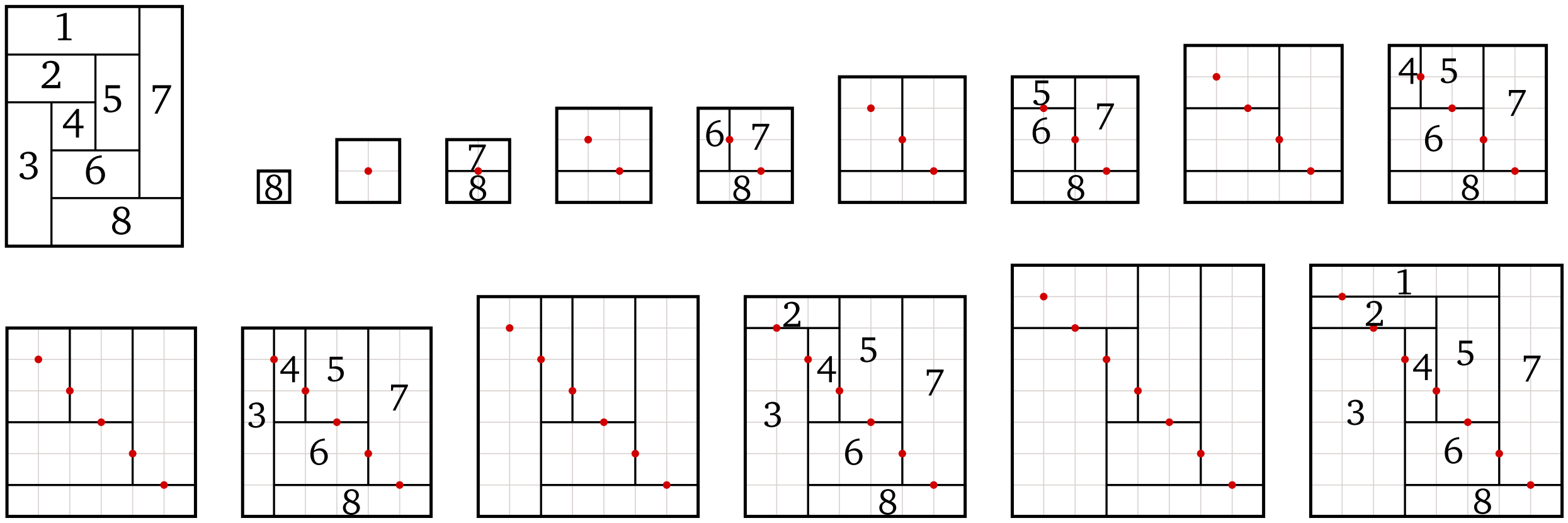}}
    \caption{Constructing the diagonal representative of a rectangulation. In the example the labeling is according to the block deletion at the NW corner, the construction is by inserting boxes at the NW corner in the reverse of the deletion order.\label{fig:diagonal-rect}}
    \end{figure}

Recall that some authors refer to a weak equivalence class of 2-dimensional rectangulations as a \term{diagonal rectangulation}. This stems from the fact that a weak rectangulation with $n$ rectangles/boxes and, hence, $n-1$ segments has a unique representative where the outer box $\outB$ is a square of sidelength $n$ and all segments are drawn along the lines of an~$n\times n$ grid in~$\outB$ such that every segment intersects the NW–SE diagonal
of $\outB$. This special representative of a weak class is its \term{diagonal representative}, recall the example in Figure~\ref{fig:weak-bijectio}. In Figure~\ref{fig:diagonal-rect} we indicate how to construct the 
diagonal along the reverse of the block deletion sequence.

\calc_figscale{33}%

The very same idea can be used to show that in the weak class of a $d$-rectangulation $\cR$ with $n$ boxes there is a \term{diagonal representative}. For the outer box $\outB$ we use a hypercube with sidelength $n$ and corners
with coordinates $0$ and $n$. The interior flats of $\cR$ are supported by integral grid planes, i.e., planes $P_i(a)$ with $a\in [n-1]$. 
Moreover, every diagonal point $a\one=(a,\ldots,a)$ has to be contained in one of the flats. 

\begin{proposition}\label{prop:diag-repr}
Every $d$-rectangulation $\cR$ has a unique weakly equivalent diagonal representative
in the outer box $\outB[0,n]$ spanned by $0\one$ and $n\one$, where $n$ is the number of blocks of~$\cR$.
\end{proposition}
\begin{proof}
For the sake of a short proof we use induction. 
We assume that $\cR$ is represented in $\outB[0,n]$, which can be achieved by scaling and translating an arbitrary given representation.
Let~$\cR'$ be the $d$-rectangulation obtained from $\cR$ with a single block deletion at $n\one$.
Let $B$ be the deleted block and $F$ be the shifting facet of the deletion. 
We assume that $F$ is an $i$-flat.

By induction we may assume that $\cR'$ has a diagonal representative in the box $\outB[0,n-1]$.
In this rectangulation consider the union of all blocks which have been enlarged when shrinking $B$.
The $i$-facets of these blocks form a $(d-1)$-dimensional box $F'$ in the $i$-plane containing $(n-1)\one$.
The box $F'$ is spanned by $(n-1)\one$ and a complementary corner $c$. 

Embed $\outB[0,n-1]$ in $\outB[0,n]$ and extend all flats which arrow a facet containing $(n-1)\one$ such
that they touch the corresponding facet of $\outB[0,n]$. Place a $(d-1)$-dimensional box spanned by 
$c+e_i$ and $n\one$ and push it as a flat down by one unit. This is the reverse of the shifting 
of flat $F$ done for the deletion of block $B$, hence the procedure recovers $\cR$ from $\cR'$. 
The obtained representation has the properties required for the diagonal representative.

Uniqueness follows from the fact that the shifting flat $F$ has to be the one passing by $(n-1)\one$. Hence, by induction, if the above representation of $\cR'$ is unique, then so is the representation of $\cR$.
\end{proof}

We remark that, as in the 2-dimensional case, the diagonal representative has the property that the diagonal is intersecting every block of the rectangulation. 
Indeed, on the diagonal there are two corners and $n-1$ points where a flat intersects, hence, $n$ gaps.
By convexity a block can have a nontrivial intersection with at most one of the gaps. Since there are $n$ blocks each block intersects the diagonal in one gap.

\begin{remark}
The existence of a diagonal representative has already been shown in~\cite{BMT26} (we nevertheless find it interesting to formalize these representations, and to provide for completeness a short proof of existence and uniqueness). Indeed, in their bijection from sub-Baxter $d$-permutations to $2^{d-1}$-floorplans, which extends the one of~\cite{ABP06} holding in the two-dimensional case, at each step  they insert a point of the permutation (points are treated by increasing $x_0$-coordinate) and in parallel they insert the corresponding block in the current floorplan, maintaining the diagonal representative.   
\end{remark}

\subsection{Volume universality}

Rectangulations have been studied in the context of VLSI where rectangular building blocks have to be arranged on a board. 
For the visualization of statistical data associated to countries \term{rectangular cartograms} can be useful. 
Here countries are represented by rectangles such that adjacent rectangles represent adjacent countries, while areas of rectangles represent numeric values.

In view of these applications it is natural to study the following problem:
Given a rectangulation $\cR$ and a weight assignment $a$ from the rectangles of
$\cR$ to $\RR_{>0}$, is it possible to find a rectangulation equivalent to $\cR$
such that $\area(R) = a(R)$ for every rectangle $R$?
If this question has a positive answer for every non-negative weight
assignment, then $\cR$ is called \term{area universal}.

Area universality of rectangulations was studied in the context of \term{weak equivalence} and
of \term{strong equivalence}. The next theorem gives the main result.
At the end of the subsection we review the history and the proofs of the theorem.

\begin{theorem}\label{thm:area-univ-2dim}
Weak rectangulations are area universal. Moreover, if the bounding rectangle~$\cB$ with the prescribed total area is fixed, 
then the representation in $\cB$ is unique.
\end{theorem}

\noindent
Note that an area-realizing representative of a weak class of rectangulations
may have a cross, i.e., a point where four rectangles meet. Knowing the weak class
means that it is clear which line of the cross belongs to one segment and 
which line is split by the center into two segments. Such non-generic
positions are unavoidable because, up to the aspect ratio of the outer rectangle, the area-realizing representative of a weak equivalence class is unique.

With Theorem~\ref{thm:main} and the decomposition tree of a $d$-rectangulation from section~\ref{sec:decomposition}, we obtain the corresponding result for $d$-rectangulations. 
Of course, we can again not expect that volume-realizing $d$-rectangulations are generic. 

\begin{theorem}\label{thm:volume-univ-ddim}
Let $\cR_0$ be a $d$-rectangulation with $n$ blocks in an outer box $\cB$ with $\vol(\cB) = A$
and $a \in \RR_{>0}^{\kern3pt n}$ with $\langle a, \one\rangle = A$. There is 
a $d$-rectangulation $\cR$ of $\cB$ that is weakly equivalent to $\cR_0$ and such that $\vol(B_i) = a_i$ for every block $B_i$ of $\cR$. Hence the weak equivalence class of $\cR_0$ is \term{volume universal}. Moreover, there is a unique such $d$-rectangulation with bounding box $\cB$.
\end{theorem}

\begin{proof}
Consider the decomposition tree of $\cR_0$.
If $B$ is a block of a rectangulation $\cR(N)$ 
associated with a node $N$ of the decomposition tree, then define $a(B) = \sum a(b)$ where the sum is over all blocks $b$ of $\cR_0$ whose leaf-node is a descendent of the node of $B$.

Assuming that $\sum_i a_i = 1$, we aim at a volume realization of $\cR_0$ in the $d$-dimensional cube~$\outB$.

We compute volume-realizing rectangulations for all nodes in a bottom-up way. Let $N$ be a node
and suppose that volume-realizing rectangulations
have been established for all the children of $N$. The rectangulation $\cR(N)$ associated with $N$ is 
either a thickening of a prime 2-dimensional rectangulation or the flats of the rectangulation are a set pairwise parallel cuts. Let $\cR_2$ be a 2-rectangulation such that $\cR(N)$ is obtained from $\cR_2$ by thickening with $d-2$ unit intervals. With Theorem~\ref{thm:area-univ-2dim} we obtain a 2-rectangulation $\cR_2'$ such that for each block $B$ of $\cR(N)$ we have $\area(b_B) = a(B)$, when $b_B$ is the rectangle whose thickening is $B$. The thickening of $\cR_2'$
yields a volume-realizing rectangulation $\cR'(N)$
where block $B$ is represented by a $d$-rectangle $B'$ with $\vol(B') = a(B)$. Let $N_B$ be the  child of $N$ in the decomposition tree which corresponds to $B$. A volume-realizing rectangulation $\cR'(N_B)$ with volume $a(B)$
has already been computed. This representation can be scaled so that its outer box matches the side length of $B'$. Since $\vol(B') = a(B)$ the volume of all $d$-rectangles in $\cR'(N_B)$ remains unaffected by the scaling. Hence, in each node on the path from a block $b$ of $\cR_0$ to the root 
of the tree we compute a rectangulation where the
$d$-rectangle representing $b$ has volume $a(b)$.

Uniqueness can also be established from bottom to top. 
Let $N$ be a node of the decomposition tree, it has to be checked that the rectangulation represented by the subtree with root $N$ has a unique volume-realizing representation inside any given outer box $B$ of the
right volume. If $N$ is a prime thickened 2-rectangulation, this follows from the already established uniqueness for the rectangulations that are inside the blocks of $N$, and from the uniqueness property for the 2-dimensional case stated in Theorem~\ref{thm:area-univ-2dim}. If $N$ is a
$\oplus$ node it follows directly from the already established uniqueness for the rectangulations that are inside the blocks.
\end{proof}

We now briefly review the different approaches that have been developed to prove Theorem~\ref{thm:area-univ-2dim}. 
Wimer, Koren, and Cederbaum~\cite{WKC88} gave the first proof of Theorem~\ref{thm:area-univ-2dim}.
They consider the dual pair of bipolar orientations associated with a weak
rectangulation~$\cR$, see Figure~\ref{fig:weak-bijectio}. Each rectangle of $\cR$
is represented by an edge in each of the two digraphs. Consider weight
assignments $w$ and $h$ for the edges of the digraphs and think of $w_i$ as
the width and $h_i$ as the height of rectangle $R_i$. It is possible to place
disjoint rectangles~$R_i$ with these sizes in a $W\times H$ rectangle,
where $W$ and $H$ are the maximal length of of directed paths in the two
digraphs respectively. The wasted area of the rectangle
placement is $\rho = W\cdot H - \sum_i w_ih_i$ . It is shown that
with the conditions $w_ih_i = a(R_i)$ there is an edge weighting of the
digraphs with waste $\rho=0$. The corresponding placement is a floorplan
realizing the prescribed areas.

Eppstein, Mumford, Speckmann, and Verbeek~\cite{EMSV12} infer existence from uniqueness.
First they show that there can be at most one rectangulation
realizing an area assignment $a \in \RR_{>0}^{\kern3pt n}$ in a fixed outer box 
$\cB$ of area $A=\sum_R a(R)$. This is done by analyzing the \term{push graph}, a directed graph encoding the segment shifting for a pair of weakly
equivalent rectangulations. The segment coordinates of rectangulations in $\cB$ 
that are weakly equivalent to $\cR$ 
form an open polytope
$P^\circ$ in $\RR^{n-1}$. Let $W:P^\circ \to \RR^{n}$ be the area map, its image is a $(n-1)$-dimensional subspace because the sum of areas of rectangles equals $A$. 
The map $W$ is continous and injective, \term{invariance of domain} implies that~$W$ is a homeomorphism.  Let $p_0\in P^\circ$ be a point 
corresponding to a fixed rectangulation $\cR$ and let~$\sigma$ be the line segment 
from $W(p_0)$ to $a$. The pullback $W^{-1}(\sigma)$ avoids the boundary of~$P^\circ$.
Hence, there  exists  some $p\in P^\circ$ with $W(p)=a$, i.e., there is a 
rectangulation realizing the prescribed areas.

Felsner~\cite{Fe14} analyzed an algorithm that computes an area
realizing rectangulation.
The algorithm was originally described in~\cite{ITK98}. Each rectangle $R_i$
of a rectangulation~$\cR$ is assigned an internal \term{air pressure} $p(i) = a(R_i)/\area(R_i)$
(the ratio of target area to current area). 
The net force acting on a segment $s$
is the difference between the integrated pressures pushing on $s$ from its two sides.
Shifting an unbalanced segment to its unique equilibrium position strictly increases the entropy $E=-\sum_i \area(R_i)\log p(i)$.
Felsner proves that under any \term{non-ignoring} segment selection rule, iteratively balancing segments makes the positions of segments converge such that in the limit rectangulation all segments are in balance. This implies 
$p(i)=1$ for all rectangles, i.e., the limit rectangulation realizes the the prescribed areas. 
The proof directly generalizes to non-uniform density measures $\mu(x,y)$ in $\cB$.

\subsection{Mapping $d$-rectangulations on point sets}

Ackerman, Barequet and Pinter~\cite{ABP06} considered a set~$\cP$ of
$n$ points such that no two points share a coordinate. A rectangulations $\cR$ with $n$ segments is \term{mapped on~$\cP$} if every segment of $\cR$ contains a point of~$\cP$.

\calc_figscale{55}%
\begin{figure}[htb]
    \centerline{\input{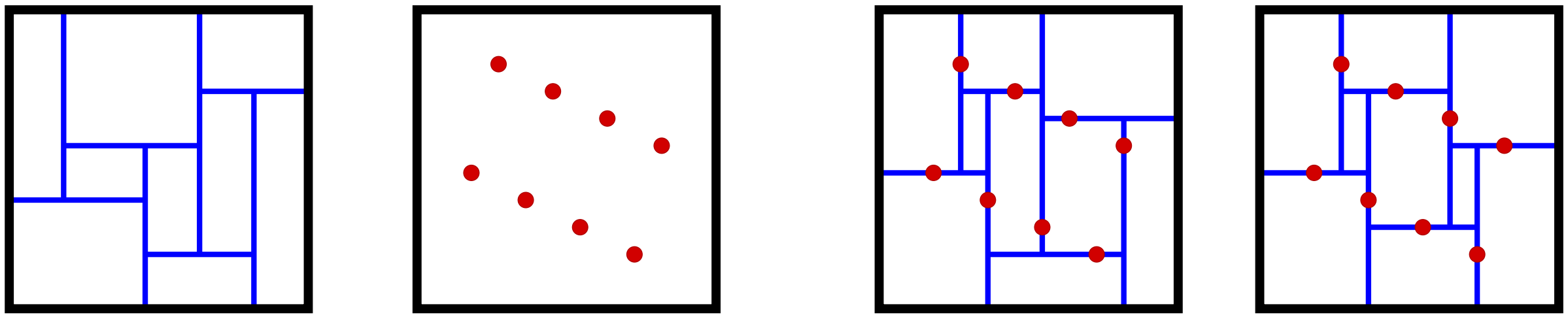}}
    \caption{A rectangulation $\cR$ with 8 segments, a point set~$\cP$ with 8 points and two 
mappings of $\cR$ on~$\cP$.\label{fig:mapping}}
    \end{figure}%


They showed that every weak rectangulation 
with $n$ segments can be mapped on every set~$\cP$ of $n$ points that forms a separable permutation in the plane. The following more general result was shown by Felsner~\cite{Fe14}, the proof is based on the air-pressure method with a density function modeling the point set. We say that a set of points is in \term{orthogonally general position (ogp)}  if no two points share a coordinate.

\begin{theorem}\label{thm:mapped-2-dim}
 Every weak rectangulation with $n$ segments can be mapped on every ogp set~$\cP$ of $n$ points.
\end{theorem}

\noindent
Note that the solution may not be unique, as shown in Figure~\ref{fig:mapping}.
Based on Theorem~\ref{thm:main} and the decomposition tree of a $d$-rectangulation, we obtain the corresponding result
for $d$-rectangulations. Let~$\cP$ be a set of $n$ points in ogp, a $d$-rectangulations $\cR$ with $n$ flats is \term{mapped on~$\cP$} if every flat of $\cR$ contains a point of~$\cP$.

\begin{theorem}\label{thm:mapped-d-dim}
 Every weak $d$-rectangulation with $n$ flats can be mapped on every ogp set~$\cP$ of $n$ points.
\end{theorem}

For the proof of the theorem we need a technical generalization of the 2-dimensional version.

\begin{proposition}\label{prop:strong-mapped-2-dim}
 Let~$\cP$ be an ogp set of $n$ points in the plane, $\cR$ be a rectangulation with $k \leq n$ segments, and
 $\ell_1,\ldots,\ell_{k+1}$ be a sequence of non-negative integers with $\sum_i \ell_i = n-k$. 
 There is a rectangulation $\cR'$ weakly equivalent to $\cR$ such that each segment of $\cR'$ contains 
 a point of~$\cP$ and for $i\in [k+1]$ the rectangle $R_i$ has $\ell_i$ points of~$\cP$ in its interior.
\end{proposition}

\begin{proof}
For $i=1,\ldots,k+1$ we substitute an arbitrary rectangulation with $\ell_i$ segments into the 
rectangle $R_i$ of $\cR$. this results in a rectangulation $\cR^+$ with $n$ segments.
By Theorem~\ref{thm:mapped-d-dim}~$\cR^+$ can be mapped on~$\cP$. If we remove all the segments
which have been added with the substitutions we have the segments of $\cR$ mapped to points of~$\cP$ and 
for $i\in [k+1]$ there are~$\ell_i$ uncovered points in $R_i$.
\end{proof}

\begin{proof}[Proof of Theorem~\ref{thm:mapped-d-dim}]
Let $\cR_0$ be a $d$-rectangulation with $n$ flats and~$\cP$ be an ogp set of $n$ points.
Let $\cB$ be a $d$-box containing all the points of~$\cP$ in its open interior.
We will construct a $d$-rectangulation $\cR$ with outer box $\cB$ which is weakly equivalent to $\cR_0$ 
such that every flat of $\cR$ contains a point of~$\cP$.

Let $N_r$ be the root of the decomposition tree of $\cR_0$. 
The rectangulation $\cR(N_r)$ associated with $N_r$ is 
either a thickening of a prime 2-dimensional rectangulation or the flats of the rectangulation are a set pairwise parallel cuts. Let $\cR_2$ be a 2-rectangulation such that a representation of $\cR(N_r)$ 
in $\cB$ is obtained from $\cR_2$ by thickening with $d-2$ intervals and let~$k$ be the number of segments
of $\cR_2$, i.e., the number of flats of $\cR(N_r)$. Think of $\cR_2$ as a rectangulation in
in a plane $\{ c + se_i + te_j : (s,t) \in \RR^2\}$. The projections of~$\cP$ to this plane yields a 
set~$\cP_2$ of $n$ points in the outer box of $\cR_2$ in orthogonally general position. 

For each rectangle/block $B$ of $\cR_2$ let $B^+$ be the corresponding/thickened block in $\cR(N_r)$.
Each block $B^+$ corresponds to a child node $N(B^+)$ of $N_r$ in the decomposition tree, 
let $\ell(B^+)$ be the number of flats of the $d$-rectangulation represented by the subtree 
with root $N(B^+)$, i.e, $\ell(B^+)$ is one less than the number of leafs of this subtree.
Note that $n = k + \sum \ell(B^+)$, where the sum is over all blocks of $\cR(N_r)$.
Since blocks of $\cR(N_r)$ correspond to rectangles of $\cR_2$ we can apply
Proposition~\ref{prop:strong-mapped-2-dim} to obtain a 2-rectangulation $\cR_2'$
whose $k$ segments are mapped to $k$ points of~$\cP_2$ and each rectangle 
$B$ with corresponding block $B^+$ contains $\ell(B^+)$ points of~$\cP_2$.
This implies that the $k$ flats of the thickening of $\cR_2'$ contain points of~$\cP$ and 
block $B^+$ of the thickening $\cR'(N_r)$ contains $\ell(B^+)$ points of~$\cP$.

Applying this procedure in top-down order to every node of the decomposition tree 
yields a $d$-rectangulation $\cR$ weakly equivalent to $\cR_0$ such that each flat of
$\cR$ contains a point of~$\cP$.
\end{proof}

\section*{Acknowledgments}

The first author would like to thank Mathieu Vall\'ee for several interesting discussions on the topic, and providing the operadic interpretation of the substitution operation described in section~\ref{sec:decomposition}. The third author is grateful to Nicolas Bonichon and Thomas Muller for interesting discussions on floorplans and their links to pattern-avoiding permutations in higher dimension; he also acknowledges partial support of the ANR project CartesEtPlus, ANR-23-CE48-0018. The authors also thank Andrei Asinowski for letting them know about the results in Eyal Ackerman's PhD thesis, after a first version of this work had been posted. 

\section*{AI usage}

AI tools were \emph{not} used in this paper.

\bibliographystyle{alpha}
\bibliography{d-rectangulations}

\end{document}